\documentclass[smallextended,final,numbook]{svjour3}

\usepackage[utf8]{inputenc}
\usepackage{newtxtext}
\usepackage{mathptmx}
\usepackage{amsfonts}
\usepackage{amstext,amssymb} 
\usepackage{tabularx}
\usepackage{longtable}
\usepackage{upgreek}
\usepackage{bm} 
\usepackage{mathtools} 
\usepackage{bbm} 
\usepackage{stmaryrd}
\usepackage{graphicx}
\usepackage[vlined,ruled,boxed,lined,algo2e,noend]{algorithm2e}
\usepackage{tikz} 
\usepackage{float}
\usepackage{multirow}
\usepackage{chngcntr} 
\usepackage{enumitem}

\usepackage[capitalize,nameinlink]{cleveref}[0.19]

\crefname{section}{section}{sections}
\crefname{subsection}{subsection}{subsections}
\Crefname{section}{Section}{Sections}
\Crefname{subsection}{Subsection}{Subsections}

\Crefname{figure}{Figure}{Figures}

\spnewtheorem{assumption}{Assumption}[section]{\bf}{\rm}
\crefname{assumption}{Assumption}{Assumptions}
\crefname{line}{Algorithm}{Algorithms}

\title{An Inexact Trust-Region Algorithm for Constrained Problems in Hilbert Space and Its Application to the Adaptive Solution of Optimal Control Problems with PDEs\footnote{This paper was previously published as a preprint on a website of Technical University of Munich in 2019. Due to restructuring of the website, the original preprint is no longer accessible.}}

\author{Sebastian Garreis \and Michael Ulbrich}

\institute{S. Garreis \and M. Ulbrich 
\at Technical University of Munich, Chair of Mathematical Optimization, Department of Mathematics, Boltzmannstr. 3, 85748 Garching b. M\"unchen, Germany\\\email{
mulbrich@ma.tum.de} 
}

\titlerunning{An Inexact Trust-Region Algorithm for Constrained Problems in Hilbert Space}
\authorrunning{S. Garreis and M. Ulbrich}

\date{Received: date / Accepted: date}

\usepackage{amsopn}

\makeatletter
\g@addto@macro{\@algocf@init}{\SetAlgoLined\SetKwInOut{Input}{Input}
\SetKwInOut{Param}{Parameters}\SetKwInOut{Output}{Output}}
\makeatother

\definecolor{tumblue}{RGB}{0,101,189} 
\definecolor{tumorange}{RGB}{227,114,34}
\definecolor{tumgreen}{RGB}{162,173,0}
\definecolor{tumivory}{RGB}{218,215,203}
\definecolor{tumdblue}{RGB}{0,82,147} 
\definecolor{tumablue}{RGB}{0,115,207} 
\definecolor{tumpurple}{RGB}{105,8,90}
\definecolor{tumyellow}{RGB}{255,220,0}
\definecolor{tumdgreen}{RGB}{0,124,48}

\newcommand{\hili}[1]{#1} 

\newenvironment{pf}{\begin{proof}\upshape}{\qed\end{proof}}

\newenvironment{df}[1][]{\begin{definition}[#1]\upshape}{\end{definition}}

\newenvironment{rem}{\begin{remark}\upshape}{\end{remark}}
\newenvironment{ass}{\begin{assumption}\upshape}{\end{assumption}}

\newenvironment{pfh}[1][]{{{\itshape #1}. \ignorespaces}}{\smartqed
}

\newcommand{\myrefchap}[1]{\cref{#1}}
\newcommand{\myrefsec}[1]{\cref{#1}}

\newcommand{\myrefthm}[1]{\cref{#1}}
\newcommand{\myreflem}[1]{\cref{#1}}
\newcommand{\myrefprop}[1]{\cref{#1}}

\newcommand{\myrefdef}[1]{\cref{#1}}
\newcommand{\myrefrem}[1]{\cref{#1}}

\newcommand{\myrefalgo}[1]{\cref{#1}}
\newcommand{\myrefass}[1]{\cref{#1}}
\newcommand{\myreffig}[1]{\cref{#1}}
\newcommand{\myreftable}[1]{\cref{#1}}

\newcommand{\citesec}{sec.\,}
\newcommand{\citechap}{chap.\,} 

\newcommand{\citethm}{Thm.\,}
\newcommand{\citelem}{Lem.\,}

\newcommand{\citedef}{Def.\,}

\newcommand{\citerem}{Remark }

\newcommand{\R}{\mathbb{R}} 
\newcommand{\N}{\mathbb{N}} 

\newcommand{\pr}{\mathbb{P}} 

\newcommand{\lin}{\mathcal{L}} 
\newcommand{\cont}{\mathcal{C}} 

\newcommand{\eps}{\varepsilon} 
\newcommand{\del}{\partial} 
\DeclareMathOperator{\diag}{diag}
\newcommand{\embed}{\iota} 
\newcommand{\intd}{\,\mathrm{d}} 

\newcommand{\arr}{\rightarrow}

\makeatletter
\providecommand*{\cupdot}{%
  \mathbin{%
    \mathpalette\@cupdot{}%
  }%
}
\newcommand*{\@cupdot}[2]{%
  \ooalign{%
    $\m@th#1\cup$\cr
    \hidewidth$\m@th#1\cdot$\hidewidth
  }%
}
\makeatother

\newcommand{\dupa}[3]{\langle #1, #2 \rangle_{{#3}^*,{#3}}}
\newcommand{\dupai}[3]{\langle #1, #2 \rangle_{{#3},{#3}^*}}

\newcommand{\dom}{\Omega} 
\newcommand{\dbd}{{\del \Omega}} 
\newcommand{\domc}{{\dom_\dcn}} 

\newcommand{\cfn}{\kappa} 
\newcommand{\cfnl}{{\underline{\cfn}}} 
\newcommand{\cfnu}{{\overline{\cfn}}} 
\newcommand{\cft}{\chi} 

\newcommand{\sps}{\Xi} 
\newcommand{\dnl}{\varphi} 

\newcommand{\detfunstyle}[1]{{#1}} 

\newcommand{\discdetfunstyle}[1]{\mathrm{#1}} 
 
\newcommand{\discdetcoefstyle}[1]{\mathsf{#1}}

\newcommand{\hind}{} 

\newcommand{\dst}{\detfunstyle{y}} 
\newcommand{\dds}{{\hat{\detfunstyle{q}}}} 
\newcommand{\dcn}{\detfunstyle{u}} 
\newcommand{\dcnsol}{\bar{\dcn}} 
\newcommand{\drs}{\detfunstyle{b}} 
\newcommand{\drf}{\detfunstyle{f}} 
\newcommand{\dlb}{\detfunstyle{u}_\mathrm{l}} 
\newcommand{\dub}{\detfunstyle{u}_\mathrm{u}} 
\newcommand{\dts}{\detfunstyle{v}} 
\newcommand{\dtt}{\detfunstyle{w}} 
\newcommand{\dcg}{\detfunstyle{w}} 
\newcommand{\dov}{\detfunstyle{p}} 
\newcommand{\das}{\detfunstyle{z}} 
\newcommand{\dre}{\detfunstyle{r}} 
\newcommand{\dmd}{\detfunstyle{m}} 
\newcommand{\dsd}{\detfunstyle{s}} 
\newcommand{\dLO}{\detfunstyle{A}} 
\newcommand{\dNO}{\detfunstyle{N}} 
\newcommand{\dCO}{\detfunstyle{B}} 
\newcommand{\dCM}{\detfunstyle{D}} 
\newcommand{\dSD}{\detfunstyle{Q}} 
\newcommand{\dCSmap}{\detfunstyle{S}} 
\newcommand{\dCAmap}{\detfunstyle{T}} 
\newcommand{\dSE}{\detfunstyle{E}} 
\newcommand{\dOF}{\detfunstyle{J}} 
\newcommand{\dRF}{\skew{4}\hat{\detfunstyle{J}}} 
\newcommand{\dSS}{\detfunstyle{Y}} 
\newcommand{\dCS}{\detfunstyle{U}} 
\newcommand{\dDS}{{\dSS^*}} 
\newcommand{\dWS}{\detfunstyle{H}} 
\newcommand{\dCSad}{{\detfunstyle{U}_\mathrm{ad}}} 
\newcommand{\ep}{p} 
\newcommand{\er}{r} 
\newcommand{\Pad}{\detfunstyle{P}_{\dCSad}} 
\newcommand{\Proj}{\detfunstyle{P}} 

\newcommand{\dbasH}{\phi} 
\newcommand{\dbasL}{\psi} 

\newcommand{\dMhH}{\discdetcoefstyle{M}\hind} 
\newcommand{\dMlH}{\discdetcoefstyle{M}\hind_{\mathsf{L}}} 
\newcommand{\dMhL}{\tilde{\discdetcoefstyle{M}}\hind} 
\newcommand{\dMhD}{{\discdetcoefstyle{M}\hind_{\dWS}}} 

\newcommand{\dsth}{\discdetfunstyle{y}\hind} 
\newcommand{\ddsh}{\hat{\discdetfunstyle{q}}\hind} 
\newcommand{\dcnh}{\discdetfunstyle{u}\hind} 
\newcommand{\dsdh}{\discdetfunstyle{s}\hind} 
\newcommand{\dtsh}{\discdetfunstyle{v}} 
\newcommand{\dtth}{\discdetfunstyle{w}} 
\newcommand{\dLOh}{\discdetfunstyle{A}\hind} 
\newcommand{\dSSh}{\discdetfunstyle{Y}\hind} 
\newcommand{\dCSh}{\discdetfunstyle{U}\hind} 
\newcommand{\dWSh}{\discdetfunstyle{H}\hind} 
\newcommand{\Phad}{\hat{\discdetfunstyle{P}}_{\dCSad}} 

\newcommand{\dstc}{\discdetcoefstyle{y}\hind} 
\newcommand{\ddsc}{\hat{\discdetcoefstyle{q}}\hind} 
\newcommand{\dcnc}{\discdetcoefstyle{u}\hind} 
\newcommand{\dasc}{\discdetcoefstyle{z}\hind} 
\newcommand{\drsc}{\discdetcoefstyle{b}\hind} 
\newcommand{\dmdc}{\discdetcoefstyle{m}\hind} 
\newcommand{\dsdc}{\discdetcoefstyle{s}\hind} 
\newcommand{\dLOc}{\discdetcoefstyle{A}\hind} 
\newcommand{\dNOc}{\discdetcoefstyle{N}\hind} 
\newcommand{\dCOc}{\discdetcoefstyle{B}\hind} 
\newcommand{\dSDc}{\discdetcoefstyle{Q}\hind} 
\newcommand{\dOFc}{\discdetcoefstyle{J}\hind} 
\newcommand{\dRFc}{\skew{3}\hat{\discdetcoefstyle{J}}\hind} 

\newcommand{\preg}{\gamma} 
\newcommand{\pssn}{\tau} 

\newcommand{\prq}{\eta} 
\newcommand{\prqo}{{\eta_1}} 
\newcommand{\prqt}{{\eta_2}} 
\newcommand{\ptrrad}{\Delta} 
\newcommand{\ptrradmax}{{\Delta_\mathrm{max}}} 
\newcommand{\prf}{\nu} 
\newcommand{\prfo}{{\nu_1}} 
\newcommand{\prft}{{\nu_2}} 
\newcommand{\prfe}{{\nu_3}} 

\newcommand{\ptrfun}[1]{\varrho_\mathrm{#1}}
\newcommand{\ptrconst}[1]{\mathfrak{c}_\mathrm{#1}}
\newcommand{\ptrconsttilde}[1]{\tilde{\mathfrak{c}}_\mathrm{#1}}
\newcommand{\ptrconm}[1]{\mathfrak{c}_{#1}}
\newcommand{\ptrfs}{\mathfrak{r}}
\newcommand{\pcdc}{\eta_3} 

\newcommand{\modgrad}{g} 
\newcommand{\critmeas}{c} 
\newcommand{\compred}{r} 
\newcommand{\objfun}{o} 
\newcommand{\proj}{p} 
\newcommand{\lsproj}{i} 
\newcommand{\armred}{e} 
\newcommand{\armfac}{f} 
\newcommand{\armfirst}{a} 
\newcommand{\armfirr}{\mathrm{a}} 
\newcommand{\linesearcho}{l1} 
\newcommand{\linesearcht}{l2} 
\newcommand{\cauchydecr}{d} 
\newcommand{\trialstepo}{t1} 
\newcommand{\trialstept}{t2} 

\newcommand{\ared}{\mathrm{ared}} 
\newcommand{\cred}{\mathrm{cred}} 
\newcommand{\pred}{\mathrm{pred}}

\newcommand{\st}{\text{ s.t. }} 
\newcommand{\egc}{e.g., } 
\newcommand{\iec}{i.e., } 
\newcommand{\wrt}{w.r.t. }

\newcommand{\alme}{a.e. }
\newcommand{\almev}{a.e.}

\newcommand{\Frechet}{Fr\'echet}

\newdimen\CdotAxis
\newcommand*{\CdotAux}[3]{%
  {%
    \settoheight\CdotAxis{$#2\vcenter{}$}%
    \sbox0{%
      \raisebox\CdotAxis{%
        \scalebox{#1}{%
          \raisebox{-\CdotAxis}{%
            $\mathsurround=0pt #2#3$%
          }%
        }%
      }%
    }%
    \dp0=0pt %
    \sbox2{$#2\bullet$}%
    \ifdim\ht2<\ht0 %
      \ht0=\ht2 %
    \fi
    \sbox2{$\mathsurround=0pt #2#3$}%
    \hbox to \wd2{\hss\usebox{0}\hss}%
  }%
}

\begin{document}

\maketitle

\begin{abstract}
This paper investigates an adaptive, inexact trust-region algorithm for
minimizing a continuously differentiable function on a closed convex set
in a Hilbert space. It allows for inexact objective function and gradient
evaluations as well as an inexactly computed projection onto the feasible set. 
The global convergence of the method is proved and the implementation
of the algorithm is discussed. 
The method is applied to the reduced formulation of an optimal
control problem governed by a semilinear elliptic partial differential
equation. A posteriori error estimators for the state and the adjoint
state are developed and it is shown how they can be used to control
the adaptive discretization such that all error bounds required
by the algorithm are satisfied.
The investigations of this paper are carried out in a way that makes
them extendible to other settings, such as
optimal control problems under uncertainty.
Numerical experiments illustrate the adaptive behavior of the method.
\end{abstract}



\section{Introduction}
\label{sec:intro}
In this paper 
we present a class of adaptive optimization methods
for solving optimal control problems which require only inexact
function and gradient information.
The 
control is subject to a general convex constraint.
For solving such problems numerically, we develop an inexact trust-region method and derive suitable a posteriori
error estimators for the class of problems under consideration -- optimal controls problems with semilinear, elliptic partial differential equations (PDEs). 

We first develop and analyze an adaptive inexact trust-region
method in a Hilbert space setting for the solution of optimization problems with
a continuously differentiable objective function and a closed convex feasible set.
It is a generalization of the algorithms in \cite{kouriheinken13,kouriheinken14}
and can handle constraints by using an inexact projection onto the
feasible set. 
We apply it to the reduced optimal control problem, which is analyzed in a
suitable function space setting.
The gradient of the reduced objective function is obtained by an adjoint
approach. 
In each iteration of the trust-region method, the cost function,
its gradient, and a criticality measure have to be evaluated up to
a certain accuracy that is determined by the algorithm based on the current iterate. 
Errors in these quantities arise from the spatial
discretization as well as from possibly inexact solvers for the discretized equations. 
Often, discretization errors can only be estimated up to unknown
multiplicative constants. The proposed algorithm can deal with this challenge
and achieves global convergence to a first-order stationary point. 
We propose an error estimation framework which expresses the required
error bounds in terms of those for the computed state, adjoint state, and
the projection onto the feasible set. To fulfill these bounds we use an
adaptive finite element (FE) grid refinement for the computation of the
projection onto a box in $L^2(\domc)$, where $\domc$ is the control domain,
and an adaptive discretization and solution technique for the state and
adjoint equation,  cf. \cite{ziems13}.

The results of this paper are developed in a form that allows to generalize them
in several directions, such as towards adaptive methods for PDE-constrained optimal control
under uncertainty, which is the topic of our subsequent paper \cite{garreisulbrich19-2}.
In particular, our a posteriori error estimators for state and adjoint
state allow for using an energy-type norm that is induced by an elliptic
operator that can be different from the one appearing in the PDE, which
gives extra freedom in designing computationally efficient error estimators.
For instance, in problems where the PDE contains random coefficients,
using the energy norm induced by a suitably chosen deterministic elliptic
operator in the error estimates has clear advantages over working with
the energy norm of the stochastic elliptic operator.

In \cite{ziems13,ziemsulbrich} adaptive solution strategies are
investigated that are related to our work. A main difference is that
\cite{ziems13,ziemsulbrich} use an all-at-once approach, more precisely,
a trust-region SQP method that computes a quasi-normal step
towards feasibility and a tangential step towards optimality
in each iteration. For this, it is required in \cite{ziems13,ziemsulbrich}
that the state space is a Hilbert space.
In this paper, we use the reduced approach
which makes our method also applicable to problems where the state space
is a Banach space. This situation arises, e.g., if a stochastic version of
the semilinear state equation discussed here is considered, cf.\
\cite{garreisulbrich19-2}, which then requires to choose a
Bochner space $L^\ep_\pr(\sps;H^1_0(\dom))$ with $\ep>2$ as the state space,
where $\sps$ denotes the domain of uncertain parameters.
Compared to earlier works, our approach is fully adaptive and reliable. While
\cite{kouriheinken13} focuses on the adaptivity of stochastic discretizations
for problems under uncertainty,
we include the FE discretization and the algebraic errors into our
adaptation strategy. Our earlier work \cite{garreisulbrich17} considers a fixed discretization and
uses a semismooth Newton method without addressing the question of global
convergence. In the current paper, we ensure global convergence by a
trust-region algorithm and use a semismooth Newton method as subproblem solver
in our numerical implementation. 
More references on adaptive methods for PDE-constrained optimal control
problems can be found in \cite{ziems13,ziemsulbrich}.

This paper is based on and uses parts of the dissertation \cite{garreisdiss}.
It is organized as follows. The 
model problem is briefly discussed in 
\cref{sec:probdet}; the inexact trust-region algorithm is presented in \cref{sec:inextrfull}. \Cref{sec:errestdet,sec:adaptdet} deal with the error control procedure for the deterministic model problem and \cref{sec:numdet} shows some numerical results including the adaptive generation of suitable FE grids. \Cref{sec:concl} concludes the paper with an outlook to the application of the algorithm to optimal control under uncertainty. 

\section{Model problem}
\label{sec:probdet}
Let $\dSS$ and $\dCS$ be Hilbert spaces
and denote by $\dDS$ 
the dual space of $\dSS$. 
We consider a state equation of the form 
\begin{equation} \label{eq:eedse}
\dSE(\dst,\dcn) = \dLO\dst + \dNO(\dst) - \dCO\dcn - \drs = 0 \in \dSS^*
\end{equation}
with a bounded linear operator $\dLO:\dSS\arr\dSS^*$ that is
strongly monotone with constant $\cfnl > 0$
(in the sense of \cite[\citedef 25.2]{zeidler2b}),
a monotone, twice continuously differentiable operator
$\dNO:\dSS\arr\dSS^*$, $\dCO\in\lin(\dCS,\dSS^*)$, and $\drs\in\dSS^*$. 
Furthermore, $\dst\in\dSS$ is the state and $\dcn\in\dCS$
is the control. 
The objective function 
\begin{equation} \label{eq:eedof}
\dOF(\dst,\dcn) = \tfrac12 \|\dSD\dst - \dds\|_\dWS^2 + \tfrac{\preg}{2}\|\dcn\|_\dCS^2
\end{equation} 
is of tracking type with a real Hilbert space $\dWS$, a desired state $\dds\in\dWS$,  $\dSD\in\lin(\dSS,\dWS)$, and $\preg>0$. 
With a nonempty, closed, and convex set of admissible controls
$\dCSad\subset\dCS$, we consider the following optimal control problem:
\begin{equation} \label{eq:optconprobdet} 
\min_{\dst\in \dSS, \dcn\in\dCS}{\dOF(\dst,\dcn)} \quad\st\quad \dSE(\dst,\dcn) = 0, \quad \dcn\in\dCSad. 
\end{equation} 

\subsection{A class of semilinear, elliptic PDEs} \label{subsec:pdeex} 
We now make the state equation more concrete and discuss a class of elliptic
PDEs.
Let $\dom\subset \R^n$, $n\in\{2,3\}$, be an open, bounded domain with Lipschitz boundary $\dbd$. We choose $\dSS := H^1_0(\dom)$ as state space,  
and equip it with the inner product $(v,\tilde v)_{H^1_0(\dom)} = \int_\dom{\nabla v \cdot \nabla\tilde v\intd x}$. 
The control space is $\dCS := L^2(\domc)$, where $\domc$ can, e.g., be a measurable subset of $\dom$ for example or---for finite-dimensional controls---$\domc = \{1,\ldots,n_\dcn\}$ for some $n_\dcn\in\N$.
The control acts on the system via a bounded linear operator $\dCM\in\lin(L^2(\domc), L^2(\dom))$. Boundary control with, \egc $\domc$ being a subset of $\dbd$ can also be handled by the algorithm presented later, but is not discussed here. We have a right-hand side
term $\drf \in L^2(\dom)$ and a coefficient function $\cfn \in L^\infty(\dom)$, which fulfills $\cfnl \leq \cfn(x) \leq \cfnu$ for almost every $x\in\dom$ with $0 < \cfnl\leq \cfnu < \infty$. The considered semilinear, elliptic PDE is 
\begin{equation} \label{eq:pdestrong} 
-\mathrm{div} \left( \cfn\, \nabla \dst \right) + \dnl(\dst) = \dCM\dcn + \drf \quad \text{(in $\dom$),} \qquad \dst = 0 \quad \text{(on $\dbd$),} 
\end{equation} 
where $\dnl:\R\arr\R$ is twice continuously differentiable and monotonically increasing. Its second derivative shall fulfill the growth condition 
\begin{equation} \label{eq:phiddgrowth} 
|\dnl''(t)| \leq a''_{\dnl} + c''_{\dnl}|t|^{\ep-3} 
\end{equation} 
for all $t\in\R$ with constants $a''_{\dnl}, c''_{\dnl} \geq 0$ and the exponent $\ep\in(3,\infty)$ if $n=2$ and $\ep\in(3,6]$ if $n=3$. 
With $\dDS = H^{-1}(\dom)$ and the definitions 
\begin{equation} \label{eq:pdefuna} 
\begin{array}{ll} 
\left\langle \dLO \dst,\ \dts \right\rangle_{\dSS^*,\dSS} = (\cfn\, \nabla \dst, \nabla \dts)_{L^2(\dom)^ n}, \quad
&\left\langle \dNO(\dst),\ \dts \right\rangle_{\dSS^*,\dSS} = \displaystyle\int_\dom{\dnl(\dst) \dts \intd x}, \\[2ex]
\left\langle \dCO \dcn,\ \dts \right\rangle_{\dSS^*,\dSS} = (\dCM\dcn,\dts)_{L^2(\dom)}, \quad 
&\left\langle \drs, \dts \right\rangle_{\dSS^*,\dSS} = (\drf, \dts)_{L^2(\dom)} 
\end{array} 
\end{equation} 
for every $\dts\in H_0^1(\dom)$, the weak formulation of \eqref{eq:pdestrong}
is given by \eqref{eq:eedse}.  

Under the standing assumptions, this state equation has a unique weak solution $\dst = \dCSmap(\dcn)\in\dSS\cap\mathcal{C}(\overline{\dom})$, see, \egc \cite[\citethm 1.25, \citerem 1.12]{hinzeoptpde}. The control-to-state mapping $\dCSmap:\dCS\arr\dSS$ is Lipschitz continuous with constant $\frac{C_\dom\,\|\dCM\|_{\lin(\dCS,L^2(\dom))}}{\cfnl}$, where $C_\dom$ comes from the embedding $L^2(\dom) \hookrightarrow H^{-1}(\dom)$, and twice continuously differentiable. Furthermore, the optimal control problem \eqref{eq:optconprobdet} admits a solution, cf. \cite[\citelem 9.4]{Ulbrich11}. 

\subsection{Derivatives of the reduced objective function} \label{subsec:derredof}
Since the state equation has a unique solution, \eqref{eq:optconprobdet} can be reduced to the control giving 
\begin{equation} \label{eq:optconreddet} 
\min_{\dcn\in\dCS}{\ \dRF(\dcn) := \dOF(\dCSmap(\dcn), \dcn)} \quad \st \quad \dcn\in\dCSad.
\end{equation} 
We use the adjoint approach \cite[\citesec 1.6]{hinzeoptpde} for the computation of the gradient and the Hessian of $\dRF$. This works because the operator $\dLO + \dNO'(\dst)$ is boundedly invertible for every $\dst\in\dSS$. The adjoint equation 
\begin{equation} \label{eq:detadjeq}
\dLO\das + \dNO'(\dst)\das = -\dSD^*(\dSD\dst - \dds) 
\end{equation} 
with $\dst = \dCSmap(\dcn)$ has a unique solution $\das = \dCAmap(\dcn)$. The derivatives of the reduced objective function $\dRF$ are given by 
\begin{align} 
\dupa{ \dRF'(\dcn)}{ w }{\dCS} &= \dupa{ \dCAmap(\dcn)}{ - \dCO w }{\dSS} + \preg(\dcn,w)_\dCS\quad\forall\ w\in\dCS, \label{eq:pointwiseder}\\ 
\nabla^2\dRF(\dcn)\dsd &= \embed\,\dCO^*h + \preg \dsd  \in\dCS \label{eq:drfhess}, 
\end{align}  
where $h\in\dSS$ solves \eqref{eq:computhessh}
with $\delta = \dCSmap'(\dcn)\dsd\in\dSS$ solving
\eqref{eq:computhessd}:
\begin{align} \label{eq:computhessh}
[\dLO + \dNO'(\dCSmap(\dcn)) ]^{*} h &=
\dSD^* \dSD \delta + \dupai{\dCAmap(\dcn)}{[\dNO''(\dCSmap(\dcn))\delta]\,\cdot}{\dSS}\\
\label{eq:computhessd}
[\dLO + \dNO'(\dCSmap(\dcn)) ]\delta &= \dCO\dsd. 
\end{align} 
Here, $\embed: \dCS^*\arr\dCS$ is the Riesz map
and it is used that $\dNO$ is twice continuously differentiable. Both $\delta$ and $h$ are uniquely determined. 

\section{An inexact trust-region algorithm}
\label{sec:inextrfull} 
To solve \eqref{eq:optconreddet}, we present an inexact and projection-based trust-region algorithm, which can be used for the adaptive solution of 
optimization problems of the form 
\begin{equation} \label{eq:aptrbasprob} 
\min_{\dcn\in\dCS}{\ \dRF(\dcn)} \quad \st \quad \dcn\in\dCSad,
\end{equation}
and prove its convergence. It generalizes a version of the algorithms presented in \cite{kouriheinken13,kouriheinken14} and extends them to constrained problems using a possibly inexactly computed projection onto the feasible set $\dCSad\subset\dCS$. This is inspired by \cite{ziems13}. 


\begin{ass} \label{ass:basprob}
	We make the following assumptions on problem \eqref{eq:aptrbasprob}: 
	\begin{itemize} 
		\item $\dCS$ is a Hilbert space. 
		\item The feasible set $\dCSad\subset\dCS$ is nonempty, closed, and convex. 
		\item The objective function $\dRF:\tilde \dCS \arr\R$ is continuously differentiable on an open set $\tilde\dCS$, $\dCSad\subset\tilde\dCS\subset\dCS$, and bounded from below on $\dCSad$. The \Frechet{} approximation condition holds uniformly on every level set, \iec for every $\tilde\dcn\in\dCSad$ we have
		\begin{equation} \label{eq:funfrechetu} 
		\sup_{\dcn\in\dCSad:\dRF(\dcn)\leq \dRF(\tilde\dcn)}{| \dRF(\dcn + \dsd) - \dRF(\dcn) - (\nabla\dRF(\dcn), \dsd)_\dCS |} = o(\|\dsd\|_\dCS) \quad (\dsd\arr 0).
		\end{equation}
	\end{itemize}
\end{ass}

\subsection{Formulation of the algorithm} 
\label{sec:formalgo}
For a comprehensive introduction to trust-region algorithms we refer to \cite{conngouldtoint}. 
In each iteration $k$ of the algorithm presented here, we use a typically, but not necessarily quadratic model $\dmd_k(\dsd)$ of  $ \dRF(\dcn^k + \dsd) - \dRF(\dcn^k)$ with the current control $\dcn^k$ 
for the computation of the 
step $\dsd^k\in\dCS$. The step computation approximately solves 
\begin{equation} \label{eq:aptrsubprob} 
\min_{\dsd\in\dCS}{\ \dmd_k(\dsd)} \quad \st \quad \dcn^k + s \in \dCSad,\quad \|\dsd\|_\dCS \leq \ptrrad_k
\end{equation}
with the current trust region radius $\ptrrad_k>0$. 
For the acceptance of the step,
we allow for inexact evaluations of $\dRF$ by using an approximation $\dRF_k$ instead of $\dRF$.
We define the actual, computed, 
and predicted reduction, respectively, as 
\begin{equation} \label{eq:apdefred}
\begin{split}
	\ared_k &:= \dRF(\dcn^k) - \dRF(\dcn^k + \dsd^k), \\ 
	\cred_k &:= \dRF_k(\dcn^k) - \dRF_k(\dcn^k + \dsd^k), \\ 
	\pred_k &:= \dmd_k(0) - \dmd_k(\dsd^k). 
\end{split}
\end{equation}
Furthermore, we define a criticality measure for the original problem \eqref{eq:aptrbasprob}, namely 
\begin{equation} \label{eq:apexcritmeas}
\chi:\tilde \dCS \arr\R_{\geq 0},\quad \chi(\dcn) := \| \dcn -  \Pad(\dcn - \pssn \nabla\dRF(\dcn))\|_\dCS
\end{equation} 
with a fixed parameter $\pssn>0$ and the projection $\Pad$ onto the feasible set. 
The function $\chi$ is continuous, and $\chi(\dcnsol) = 0$ holds if and only if $\dcnsol$ is a first order critical point for \eqref{eq:aptrbasprob}. 
In addition, a criticality measure for problem \eqref{eq:aptrsubprob} without the trust-region constraint is defined: 
\begin{equation} \label{eq:critmeastr}
\tilde \chi_k:\dCS\arr\R_{\geq 0},\quad \tilde\chi_k(\dsd) := \| \dcn^k + \dsd -  \Pad(\dcn^k  + \dsd - \pssn \nabla\dmd_k(\dsd))\|_\dCS.
\end{equation}
The condition $\tilde\chi_k(\bar\dsd) = 0$ holds if and only if $\bar\dsd$ is first order critical for the problem 
\begin{equation} \label{eq:aptrmodprob} 
\min_{s\in\dCS}{\ \dmd_k(s)} \quad \st  \quad \dcn^k + s \in \dCSad.
\end{equation}
Typically, the projection is also not computed exactly. 
Therefore, we introduce the \emph{approximate criticality measure} for problem \eqref{eq:aptrmodprob}, 
\begin{equation} \label{eq:apapprcritmeas} 
\chi_k:\dCS\arr\R_{\geq 0},\quad \chi_k(\dsd) := \| \dcn^k + \dsd -  \Phad(\dcn^k  + \dsd - \pssn \nabla\dmd_k(\dsd))\|_\dCS,
\end{equation}
now with an \emph{approximate} projection $\Phad:\dCS\arr\dCSad$ onto the feasible set. This can be \emph{any} mapping approximating the exact projection. Especially, it does not have to fulfill the variational inequality defining the projection on some discrete subspace $\dCSh\subset\dCS$. In contrast to that, the properties of the discrete projection are used in \cite[\citelem 5.3, \citelem 5.5]{ziems13} when proving the Cauchy decrease condition although an approximate version is used in the final implementation there \cite[\citesec 5.2]{ziems13}.

{To ensure global convergence of the algorithm we have to control the following quantities: 
	\begin{itemize}
		\item The inexactness of the model gradient:
		\begin{equation} \label{eq:apinexmodgrad} 
		\hili{\| \nabla \dmd_k(0) - \nabla \dRF(\dcn^k) \|_{\dCS} \leq \ptrfun{\modgrad}(\ptrrad_k)}, 
		\end{equation} 
		where 
		$\ptrfun{\modgrad}:\R_{> 0}\arr\R_{\geq 0}$ is a function satisfying $\lim_{t\arr 0^+}{\ptrfun{\modgrad}(t)} = 0$, \egc $\ptrfun{\modgrad}(t) = \ptrconst{\modgrad} t$, $\ptrconst{\modgrad}>0$. 
		\item The inexactness of the approximate criticality measure: 
		\begin{equation} \label{eq:apinexcritmeas} 
		\hili{|\chi_k(0) - \chi(\dcn^k)| \leq \ptrfun{\critmeas}(\chi_k(0))}, 
		\end{equation} 
		where $\ptrfun{\critmeas}:\R_{\geq 0}\arr\R_{\geq 0}$ is a function satisfying $\lim_{t\arr 0^+}{\ptrfun{\critmeas}(t)} = 0$ and $\ptrfun{\critmeas}(0)=0$, \egc $\ptrfun{\critmeas}(t) = \ptrconst{\critmeas} t$, $\ptrconst{\critmeas}>0$. 
		\item The quality of the computed reduction: 
		\begin{equation} \label{eq:apinexred} 
		\hili{| \ared_k - \cred_k | \leq \ptrfun{\compred}(\pcdc \min\{ \pred_k , \ptrfs_k \})}, 
		\end{equation} 
		with $\pcdc < \min\{\prqo,1-\prqt\}$, where  $0<\prqo<\prqt<1$ are a priori chosen parameters for assessing the quality of the model, a forcing sequence $(\ptrfs_k)_{k\in\N_0}\subset\R_{> 0}$ fulfilling $\lim_{k\arr\infty}{\ptrfs_k} = 0$, and 
		a function $\ptrfun{\compred}:\R_{> 0}\arr\R_{\geq 0}$ fulfilling $\ptrfun{\compred}(t) \leq t$ for all $t \in (0,\bar t]$ with some fixed $\bar t > 0$, \egc $\ptrfun{\compred}(t) = \ptrconst{\compred} t^{\mathfrak{e}_\mathrm{\compred}}$, $\ptrconst{\compred} > 0$, $\mathfrak{e}_\mathrm{\compred} > 1$. Note that $\ptrfun{\compred}(t) = t$ would also be possible, but then it is not sufficient to know the error in \eqref{eq:apinexred} up to an unknown, multiplicative constant. 
	\end{itemize}
}

A trial step $\dsd^k \in \dCSad-\dcn^k$, $\|\dsd^k \|_\dCS \leq \ptrrad_k$, has to fulfill the decrease condition 
\begin{equation} \label{eq:aptsdecr} 
\hili{ \pred_k = \dmd_k(0) - \dmd_k(\dsd^k) \geq \ptrfun{\trialstepo}(\chi_k(0)) \cdot \min\{\ptrfun{\trialstept}(\chi_k(0)) , \ptrrad_k\} }
\end{equation}
with monotonically increasing functions $\ptrfun{\trialstepo},\ptrfun{\trialstept}:\R_{> 0} \arr \R_{> 0}$. 
These functions must be chosen such that \eqref{eq:aptsdecr} is satisfiable by, \egc a generalized Cauchy point, see \myrefsec{subsec:gencauchy}. A possible example is $\ptrfun{\trialstepo}(t) = \ptrconst{\trialstepo} t$, $\ptrfun{\trialstepo}(t) = \ptrconst{\trialstept} t$ with $\ptrconst{\trialstepo}, \ptrconst{\trialstept} > 0$. 

The complete method is listed in \myrefalgo{algo:tr}. All iterates $\dcn^k$ belong to $\dCSad$ since $\dsd^k\in \dCSad-\dcn^k$ is required for all trial steps. Therefore, it is sufficient to assume differentiability of $\dRF$ only in an open neighborhood $\tilde \dCS$ of $\dCSad$, see \myrefass{ass:basprob}. 

\SetEndCharOfAlgoLine{}
\begin{algorithm2e}[ht] \label{algo:tr} 
	\caption{Inexact trust-region method for solving problem \eqref{eq:aptrbasprob}} 
	\normalsize 
	\KwIn{Initial iterate ${\dcn}^0\in\dCSad$} 
	\Param{
		$\pssn > 0$, 
		error control functions $\ptrfun{\critmeas}$, $\ptrfun{\modgrad}$, $\ptrfun{\trialstepo}$, $\ptrfun{\trialstept}$, $\ptrfun{\compred}$, 
		forcing sequence $(\ptrfs_k)_{k\in\N_0}\subset\R_{> 0}$, $\lim_{k\arr\infty}{\ptrfs_k} = 0$, 
		$\ptrradmax\in(0,\infty]$, 
		$\ptrrad_0\in\R_{>0}$ \st $\ptrrad_0 \leq \ptrradmax$, \linebreak  
		$0<\prqo<\prqt<1$ and $0 < \pcdc \leq \min\{\prqo,1-\prqt\}$, 
		$0<\prfo < 1 \leq \prft < \prfe$.}  
	\KwOut{Sequences $(\dcn^k)_{k\in\N_0}\subset\dCSad$, $(\ptrrad_k)_{k\in\N_0}\subset\R_{>0}$, $(\chi_k(0))_{k\in\N_0}\subset\R_{\geq 0}$} \vspace*{0.5ex} 
	\For{$k := 0,1,2,\ldots$}{
		Choose a model $\dmd_k:\dCS\arr\R$ and an approximate projection $\Phad:\dCS\arr\dCSad$ such that \eqref{eq:apinexmodgrad} and \eqref{eq:apinexcritmeas} hold. Compute $\chi_k(0)$ using $\dmd_k$ and $\Phad$. \\[1ex]  
		\If{$\chi_k(0) = 0$,}{\quad set $\dcn^{\ell} := \dcn^k$, $\ptrrad_\ell := \ptrrad_k$, and $\chi_\ell(0) = 0$ for all $\ell \geq k+1$ and STOP.} 
		\vspace*{1ex}
		Compute a trial step $\dsd^k\in\dCSad-\dcn^k$, $\|\dsd^k\|_\dCS\leq \ptrrad_k$, fulfilling \eqref{eq:aptsdecr} with the computed $\chi_k(0)$, see \myrefsec{subsec:gencauchy}. \\[1ex] 
		Compute $\pred_k$ 
		and $\cred_k$ by \eqref{eq:apdefred} with $\dRF_k$ such that \eqref{eq:apinexred} holds. \\[1ex] 
		\uIf{$\frac{\cred_k}{\pred_k} < \prqo$ (unsuccessful step),}{\qquad $\dcn^{k+1} := \dcn^k$, choose $\ptrrad_{k+1} \in (0, \prfo \ptrrad_k ]$. } 
		\uElseIf{$\frac{\cred_k}{\pred_k} \in [\prqo,\prqt)$ (successful step),}{\qquad $\dcn^{k+1} := \dcn^k + \dsd^k$, choose $\ptrrad_{k+1} \in [\prfo \ptrrad_k, \min\{ \prft \ptrrad_k, \ptrradmax\}]$. } 
		\ElseIf{$\frac{\cred_k}{\pred_k} \geq \prqt$ (very successful step),}{\qquad $\dcn^{k+1} := \dcn^k+\dsd^k$, choose $\ptrrad_{k+1} \in [\min\{\prft\ptrrad_k,\ptrradmax\}, \min\{\prfe\ptrrad_k,\ptrradmax\}]$. } 
	}
	\vspace*{1ex}
\end{algorithm2e} 


\subsection{Convergence proof} 
Provided all conditions in \myrefalgo{algo:tr} can be satisfied, we prove its convergence. 
This means that we assume for now that an adequate model, approximate projection, trial step, and inexact objective function exist in each iteration. 
We discuss this in \myrefsec{subsec:gencauchy}. 

We require the following assumption in addition to \myrefass{ass:basprob} to prove the convergence result given in \myrefthm{thm:trconv}. 
\begin{ass} \label{ass:algo}
	Each model $\dmd_k:\dCS\arr\R$ is continuously differentiable and fulfills 
	\begin{align} 
		&\sup_{k\in\N_0}{|\dmd_k(\dsd) - \dmd_k(0) - (\nabla\dmd_k(0),\dsd)_\dCS|} = o(\|\dsd\|) \quad (\dsd \arr 0), \label{eq:modfrechetu} \\ 
		&\| \nabla \dmd_k(\dsd) - \nabla\dmd_k(\hat\dsd) \|_\dCS \leq \ptrconm{\dmd_k} \|\dsd-\hat\dsd\|_\dCS \label{eq:modgradlipu}
	\end{align}
	for all $\dsd,\hat\dsd\in \dCSad-\dcn^k$, $\|\dsd\|_\dCS \leq \ptrrad_k$, $\|\hat\dsd\|_\dCS \leq \ptrrad_k$ with some $\ptrconm{\dmd_k} > 0$. 
    This means that the \Frechet{} approximation condition holds uniformly over all models
	and the model gradients are Lipschitz continuous on the 
	feasible search directions. 
	The Lipschitz constants shall be bounded uniformly: $\ptrconm{\dmd_k} \leq \ptrconm{\dmd}$ for some $\ptrconm{\dmd} > 0$ and all $k\in\N_0$. 
\end{ass}

\begin{theorem} \label{thm:trconv} 
	Let \cref{ass:basprob,ass:algo} hold and let the sequence $( \dcn^k )_{k\in\N_0} \subset \dCS$ be generated by \myrefalgo{algo:tr}. 
	Then,  
	\(
	\liminf_{k\arr \infty}{\chi(\dcn^k)} = 0
	\)
	holds with the criticality measure $\chi$ defined in \eqref{eq:apexcritmeas}.
\end{theorem} 

To prove \myrefthm{thm:trconv}, we adapt the convergence proof from \cite{kouriheinken14}. The following two lemmas are needed to show the final result. 

\begin{lemma} \label{lem:convtrrad} 
	Let \cref{ass:basprob,ass:algo} hold and let the sequence of inexact criticality measures (as defined in \eqref{eq:apapprcritmeas}) generated by \myrefalgo{algo:tr} satisfy 
	\begin{equation} \label{eq:limchinz}
	\chi_k(0) \geq \eps > 0 \quad \text{ for all } k \geq K_1 \in \N_0 
	\end{equation} 
	for some fixed $\eps>0$. Then, $\lim_{k\arr\infty}{\ptrrad_k} = 0$ holds for the sequence of corresponding trust-region radii. 
\end{lemma} 

\begin{pf} 
	First observe that the termination criterion ``$\chi_k(0) = 0$'' in the algorithm is not met for \emph{any} $k\in\N_0$ by assumption, because $\chi_k(0) = 0$ for some $k\in\N_0$ would yield $\chi_\ell(0) = 0$ for all $\ell \geq k$, which contradicts \eqref{eq:limchinz}. Moreover, $\pred_k > 0$ holds for all $k\in\N_0$ due to \eqref{eq:aptsdecr}, the \hili{positivity property of $\ptrfun{\trialstepo}$ and $\ptrfun{\trialstept}$}, and $\chi_k(0) > 0$, $\ptrrad_k>0$. 
	Due to \hili{$\lim_{k\arr\infty}{\ptrfs_k} = 0$} and \hili{$\ptrfun{\compred}(t) \leq t$ for small enough $t$}, 
	it holds that 
	\[ 
	\ptrfun{\compred}(\pcdc \min\{ \pred_k , \ptrfs_k \}) \leq \pcdc \pred_k \quad \text{ for all } k \geq K_2 \in \N_0
	\]
	with some $K_2 \geq K_1$. By \eqref{eq:apinexred} we thus get 
	\[ 
	| \ared_k - \cred_k | \leq \pcdc \pred_k \quad \text{ for all } k \geq K_2. 
	\]
	This implies 
	\begin{equation} \label{eq:aredlb}
	\ared_k = \cred_k + \ared_k - \cred_k \geq \cred_k - \pcdc \pred_k = \bigl( \tfrac{\cred_k}{\pred_k} - \pcdc \bigr) \pred_k 
	\end{equation}
	for all $k \geq K_2$. This is well-defined due to $\pred_k> 0$. \\
	Now we show that $\sum_{k=0}^\infty{\ptrrad_k} < \infty$ follows from \eqref{eq:limchinz}.
	For all unsuccessful steps $k\in \mathcal{I}_\mathrm{u}\subset\N_0$ we have $\ptrrad_{k+1} \leq \prfo \ptrrad_k$ with the parameter \hili{$\prfo\in (0,1)$}. Thus, if there are only finitely many (very) successful steps, the sequence $(\ptrrad_k)_{k\in\N_0}$ is summable since then $\ptrrad_k \leq \prfo^{k-K_3}\ptrrad_{K_3}$ for all $k \geq K_3$ for some $K_3\in\N_0$. In the following, we consider the case of infinitely many (very) successful steps. 
	For a (very) successful step $k\in \mathcal{I}_\mathrm{s} = \N_0\setminus \mathcal{I}_\mathrm{u}$, \iec \[\tfrac{\cred_k}{\pred_k} \geq \prqo \text{ and } \ptrrad_{k+1} \leq \min\{\prfe\ptrrad_k,\ptrradmax\} \leq \prfe \ptrrad_k,
	\] 
	we deduce from \eqref{eq:aredlb} and \eqref{eq:aptsdecr}: 
	\begin{equation} \label{eq:aredlower}
	\begin{split} 
	\ared_k &\geq \bigl( \tfrac{\cred_k}{\pred_k} - \pcdc \bigr) \pred_k \geq (\prqo-\pcdc)\pred_k \\ 
	&\geq (\prqo-\pcdc)\cdot \ptrfun{\trialstepo}(\chi_k(0)) \cdot \min\{\ptrfun{\trialstept}(\chi_k(0)) , \ptrrad_k\} \\ 
	&\geq (\prqo-\pcdc)\cdot \ptrfun{\trialstepo}(\eps) \cdot \min\{\ptrfun{\trialstept}(\eps) , \ptrrad_k\} > 0,
	\end{split}
	\end{equation}
	for all $k\in \mathcal{I}_\mathrm{s}$, $k\geq K_2$, where we used 
	that \hili{$\ptrfun{\trialstepo}$ and $\ptrfun{\trialstept}$ are increasing}. Since by \myrefass{ass:basprob}, the \hili{sequence $(\dRF(\dcn^k))_{k\in \mathcal{I}_\mathrm{s}}$ is bounded from below}, we get 
	\begin{equation} \label{eq:aredsumm}
	0 \leq \sum_{k\in \mathcal{I}_\mathrm{s}, k\geq K_2}{\ared_k} = \sum_{k\in \mathcal{I}_\mathrm{s},k\geq K_2}{\bigl(\dRF(\dcn^k) - \dRF(\dcn^{k+1})\bigr)} = \sum_{k=K_2}^\infty{\bigl(\dRF(\dcn^k) - \dRF(\dcn^{k+1})\bigr)} < \infty
	\end{equation}
	using that $\dcn^{k+1} = \dcn^k +\dsd^k$ in the case of a (very) successful step and $\dcn^{k+1} = \dcn^k$ in the case of an unsuccessful step. Due to \hili{$\prqo > \pcdc$}, \hili{$\ptrfun{\trialstepo}(\eps)> 0$, $\ptrfun{\trialstept}(\eps) > 0$} and $\lim_{\mathcal{I}_\mathrm{s} \ni k\arr\infty}{\ared_k} = 0$ (by \eqref{eq:aredsumm}), it follows from \eqref{eq:aredlower} that $\ptrrad_k \leq \frac{\ared_k}{(\prqo-\pcdc)\cdot \ptrfun{\trialstepo}(\eps)}$ for all $k\in \mathcal{I}_\mathrm{s}$, $k\geq K_4$, with some sufficiently large $K_4\in\N_0$, $K_4 \geq K_2$, and thus, by \eqref{eq:aredsumm},  
	\begin{equation} \label{eq:succradsumm}
	0 \leq \sum_{k\in \mathcal{I}_\mathrm{s}}{\ptrrad_k} < \infty. 
	\end{equation}
	Now we consider two (very) successful steps $\tilde k, \hat k\in \mathcal{I}_\mathrm{s}$, $\hat k \geq \tilde k +2$ with only unsuccessful steps $k \in \{\tilde k + 1,\ldots, \hat k -1\}$ in between. Hence, we have $\ptrrad_k \leq \prfe \prfo^{k-\tilde k - 1}\ptrrad_{\tilde k}$ for $\tilde k +1 \leq k \leq \hat k -1$ and thus (using the geometric series with \hili{$\prfo\in(0,1)$})
	\[ 
	\Sigma(\tilde k) := \sum_{k=\tilde k}^{\hat k -1}{\ptrrad_k} \leq \ptrrad_{\tilde k} \Bigl( 1 + \prfe \sum_{\ell = 0}^{\hat k - \tilde k - 2}\prfo^\ell \Bigr) \leq \ptrrad_{\tilde k} \Bigl( 1 + \tfrac{\prfe}{1-\prfo} \Bigr).
	\]
	Additionally, for $\tilde k \in \mathcal{I}_\mathrm{s}$ such that $\tilde k + 1 \in \mathcal{I}_\mathrm{s}$ we set $\Sigma(\tilde k) = \ptrrad_{\tilde k}$ and in the case $0 \notin \mathcal{I}_\mathrm{s}$ we set and estimate 
	\[ \Sigma(0) := \sum_{k=0}^{\hat k -1}{\ptrrad_k} \leq \ptrrad_0 \Bigl(\sum_{\ell = 0}^{\hat k - 1}\prfo^\ell \Bigr) \leq \ptrrad_0 \cdot \tfrac{1}{1 - \prfo}, 
	\]
	where $\hat k = \min \mathcal{I}_\mathrm{s}$. 
	Therefore, 
	\[ 
	0 \leq \sum_{k=0}^\infty{\ptrrad_k} = \sum_{\tilde k\in \mathcal{I}_\mathrm{s} \cup \{0\}}{\Sigma(\tilde k)} \leq \Bigl( 1 + \tfrac{\prfe}{1-\prfo} \Bigr) \cdot \sum_{\tilde k\in \mathcal{I}_\mathrm{s} \cup \{0\}}{\ptrrad_{\tilde k}} < \infty
	\]
	follows with $\Sigma(\tilde k) \leq \ptrrad_{\tilde k} \bigl( 1 + \tfrac{\prfe}{1-\prfo} \bigr)$ for all $\tilde k \in \mathcal{I}_\mathrm{s} \cup \{0\}$ (using \hili{$\prfe \geq 1$}) and \eqref{eq:succradsumm}.  We see that $(\ptrrad_k)_{k\in\N_0}$ is summable and thus $\lim_{k\arr\infty}{\ptrrad_k} = 0$. 
\end{pf}

\begin{lemma} \label{lem:convinexcrit} 
	Under \cref{ass:basprob,ass:algo} 
	\begin{equation} \label{eq:apcritmeasconv}
	\liminf_{k\arr \infty}{\chi_k(0)} = 0
	\end{equation}
	holds true 
	for every sequence generated by \myrefalgo{algo:tr}, where the inexact criticality measure $\chi_k$ is defined as in \eqref{eq:apapprcritmeas}.
\end{lemma}
\begin{pf} 
	For a proof by contradiction, assume that \eqref{eq:apcritmeasconv} is false, giving that 
	\eqref{eq:limchinz}
	is true for some fixed $\eps>0$. By \myreflem{lem:convtrrad} we have that $\lim_{k\arr\infty}{\ptrrad_k} = 0$ and thus $\lim_{k\arr\infty}{\|\dsd^k\|_\dCS} = 0$. 
	In analogy to \eqref{eq:aredlb}, we can estimate 
	\begin{equation} \label{eq:estcred} 
	\cred_k \geq \ared_k - | \ared_k - \cred_k | \geq \ared_k - \pcdc \pred_k
	\end{equation}
	for all $k \geq K_2 \geq K_1$. 
	As in \eqref{eq:aredlower} we infer
	\[ 
	\pred_k \geq \ptrfun{\trialstepo}(\eps)\cdot\ptrrad_k
	\]
	for all $k \geq K_5$ with some sufficiently large $K_5 \in \N_0$, $K_5 \geq K_2$, due to \eqref{eq:aptsdecr} and $\lim_{k\arr\infty}{\ptrrad_k} = 0$, \iec $\ptrrad_k \leq \ptrfun{\trialstept}(\eps)$ for all $k\geq K_5$ because \hili{$\ptrfun{\trialstept}(\eps) > 0$}. Thus, 
	\begin{equation} \label{eq:odeltabound}
	|o(\ptrrad_k)| \leq (1 - \pcdc - \prqt) \pred_k
	\end{equation} 
	for all $k\geq K_6$ with $K_6\geq K_5\geq K_2$ sufficiently large, since \hili{$(1 - \pcdc - \prqt) > 0$}. Using this and the bounds indicated below, we estimate for $k \geq K_6$ and using $\dsd_k \arr 0$: 
	\begin{align*} 
	\cred_k \stackrel{\eqref{eq:estcred}}{\geq} &\ \ared_k - \pcdc \pred_k 
	\stackrel{\eqref{eq:funfrechetu}}{\geq} 
	- (\nabla \dRF(\dcn^k), \dsd^k)_\dCS - \pcdc \pred_k - |o(\|\dsd^k\|)| \\
	\stackrel{\eqref{eq:modfrechetu}}{\geq} &\ \pred_k + (\nabla \dmd_k(0), \dsd^k)_\dCS - (\nabla J(\dcn^k), \dsd^k)_\dCS - \pcdc \pred_k - |o(\|\dsd^k\|)| \\
	\geq &\ (1-\pcdc)\pred_k - \| \nabla \dmd_k(0) - \nabla \dRF(\dcn^k) \|_\dCS \|\dsd^k\|_\dCS - |o(\|\dsd^k\|)| \\
	\stackrel{\substack{\eqref{eq:apinexmodgrad}, \\ \|\dsd^k\|_\dCS\leq\ptrrad_k}}{\geq} &\ (1-\pcdc)\pred_k - \ptrfun{\modgrad}(\ptrrad_k)\ptrrad_k - |o(\ptrrad_k)| 
	\stackrel{\substack{\hili{\ptrfun{\modgrad}(t) \arr 0} \\ \hili{(t\arr 0^+)}}}{\geq} 
	(1-\pcdc)\pred_k - |o(\ptrrad_k)| \\
	\stackrel{\eqref{eq:odeltabound}}{\geq} &\ (1-\pcdc)\pred_k - (1 - \pcdc - \prqt) \pred_k = \prqt \pred_k
	\end{align*} 
	Note that $\dcn^k\in\{\dcn\in\dCSad: \dRF(\dcn) \leq \dRF(\dcn^{K_2})\}$ holds for all $k\geq K_2$ due to \eqref{eq:aredlower} so that \eqref{eq:funfrechetu} is applicable. In fact, the objective function values $(\dRF(\dcn^k))_{k\geq K_2}$ are non-increasing since \eqref{eq:aredlower} holds for (very) successful steps and the function values do not change for unsuccessful steps. 
	Using $\pred_k > 0$ as in the proof of \myreflem{lem:convtrrad}, it follows that $\frac{\cred_k}{\pred_k} \geq \prqt$ for all $k\geq K_6$, \iec all steps $k \geq K_6$ are successful giving $\ptrrad_{k+1} \geq \min\{\prft \ptrrad_k, \ptrradmax\} \geq \ptrrad_k > 0$ due to \hili{$\prft \geq 1$}. This contradicts $\lim_{k\arr\infty}{\ptrrad_k} = 0$, proving \eqref{eq:apcritmeasconv}.   
\end{pf}

Using \myreflem{lem:convinexcrit}, the proof of \myrefthm{thm:trconv} is very short: \\
\begin{pfh}[Proof of \myrefthm{thm:trconv}]Due to \eqref{eq:apinexcritmeas} we have 
	\[ 
	\chi(\dcn^k) \leq  \chi_k(0) + | \chi_k(0) - \chi(\dcn^k) | \leq \chi_k(0) + \ptrfun{\critmeas}(\chi_k(0)). 
	\]
	This is also true if the algorithm is stopped due to $\chi_k(0) = 0$, because then $\chi(\dcn^k) = 0$ follows from \eqref{eq:apinexcritmeas}. Therefore, $\chi(\dcn^\ell) = \chi(\dcn^k) = 0 = \chi_\ell(0)$ for all $\ell \geq k$. 
	The bound on $\chi(\dcn^k)$ and \hili{$\lim_{t\arr 0^+}{\ptrfun{\critmeas}(t)} = 0$ as well as $\ptrfun{\critmeas}(0)=0$} show
	\begin{equation*} 
	0 \leq \liminf_{k\arr\infty}{\chi(\dcn^k)} \leq \liminf_{k\arr\infty}{\chi_k(0) + \ptrfun{\critmeas}(\chi_k(0))} = 0. \qquad\qed%
	\end{equation*}%
\end{pfh}

\subsection{Satisfying the conditions required by the algorithm} \label{subsec:gencauchy}
We show that \myrefalgo{algo:tr} is realizable, \iec that all requirements can be met under certain assumptions. This includes the computation of a generalized Cauchy point satisfying \eqref{eq:aptsdecr}. 
We use the proposed error functions 
$\ptrfun{\modgrad}(t) = \ptrconst{\modgrad} t$ etc. and suppose that we can compute the objective function, its gradient, and the projection onto the feasible set to any given accuracy in each iteration $k$. 
Then, we have bounds of the form
\begin{equation} \label{eq:epscomp}
	\begin{split} 
	&\text{(a) }\ |\dRF_k(\dcn) - \dRF(\dcn) | \leq c_\mathrm{\objfun} \eps_\mathrm{\objfun}, \qquad 
	\text{(b) }\ \|\nabla\dmd_k(0) - \nabla\dRF(\dcn^k) \|_\dCS \leq c_\mathrm{\modgrad} \eps_\mathrm{\modgrad}, \\ 
	&\text{(c) }\ \| \Pad (\dcg^k(t)) - \Phad (\dcg^k(t)) \|_\dCS \leq c_\mathrm{\proj}\eps_\mathrm{\proj}  
	\end{split}
\end{equation}
with arbitrarily small, computable tolerances $\eps_\mathrm{\objfun}, \eps_\mathrm{\modgrad}, \eps_\mathrm{\proj} > 0$. The constants  $c_\mathrm{\objfun}, c_\mathrm{\modgrad}, c_\mathrm{\proj} > 0$ are fixed, but possibly unknown, as it can happen in the PDE context when applying a posteriori error estimates. Here, $\dcn^k\in\dCSad$ is the current iterate, and $\dcn = \dcn^k$ or $\dcn = \dcn^k + \dsd^k$ with $\dsd^k$ being the 
trial step. Furthermore, $\dcg^k(t) := \dcn^k - t \nabla \dmd_k(0) \in \dCS$ with a suitable gradient stepsize $t>0$. 

\subsubsection*{Model and approximate projection} 
We ensure \eqref{eq:apinexmodgrad} and \eqref{eq:apinexcritmeas} by computing the gradient and the projection accurately enough, \iec we choose arbitrary constants $\ptrconsttilde{\critmeas},\ptrconsttilde{\modgrad},\ptrconsttilde{\proj} > 0$ and require \eqref{eq:epscomp} (b,c) with the computable bounds 
\begin{equation} \label{eq:inexgp}
	\text{(a) }\ \eps_\mathrm{\modgrad} \leq \min\{ \ptrconsttilde{\critmeas}\chi_k(0) , \ptrconsttilde{\modgrad}\ptrrad_k\}, \quad
	\text{(b) }\ \eps_\mathrm{\proj} \leq \ptrconsttilde{\proj} \chi_k(0). 
\end{equation}

\begin{proposition} \label{prop:inexproj}
	Let \eqref{eq:inexgp} and \eqref{eq:epscomp} (b,c) with $t=\pssn$ hold true.  
	Then, \eqref{eq:apinexmodgrad} and \eqref{eq:apinexcritmeas} follow with $\ptrfun{\modgrad}(t) = \ptrconst{\modgrad} t$, $\ptrconst{\modgrad} = c_\mathrm{\modgrad}\ptrconsttilde{\modgrad}$, and $\ptrfun{\critmeas}(t) = \ptrconst{\critmeas} t$, $\ptrconst{\critmeas} =  c_\mathrm{\proj} \ptrconsttilde{\proj} + \pssn c_\mathrm{\modgrad} \ptrconsttilde{\critmeas}$, respectively. 
\end{proposition} 
\begin{pf} 
	The estimate \eqref{eq:apinexmodgrad} follows directly by combining \eqref{eq:epscomp} (b) and \eqref{eq:inexgp} (a). 
	Using the definitions \eqref{eq:apexcritmeas}, \eqref{eq:critmeastr}, and \eqref{eq:apapprcritmeas}, we estimate
	{\allowdisplaybreaks
	\begin{align}
	| \chi_k(0) - \chi(\dcn^k) | \leq&\ | \chi_k(0) - \tilde \chi_k(0) | + | \tilde\chi_k(0) - \chi(\dcn^k) | \nonumber \\ 
	\leq&\ \| \Pad(\dcn^k  - \pssn \nabla\dmd_k(0)) - \Phad(\dcn^k - \pssn \nabla\dmd_k(0))\|_\dCS \nonumber \\* 
	&\ + \| \Pad(\dcn^k - \pssn \nabla\dRF(\dcn^k)) - \Pad(\dcn^k  - \pssn \nabla\dmd_k(0))\|_\dCS \nonumber \\ 
	\leq&\  \| [\Pad - \Phad](\dcn^k  - \pssn \nabla\dmd_k(0)) \|_\dCS + \pssn \| \nabla \dmd_k(0) - \nabla \dRF(\dcn^k) \|_\dCS \label{eq:chikest} \\ 
	\leq&\ c_\mathrm{\proj}\ptrconsttilde{\proj} \chi_k(0) + \pssn c_\mathrm{\modgrad} \ptrconsttilde{\critmeas} \chi_k(0) = \ptrfun{\critmeas}(\chi_k(0)), \nonumber   
	\end{align}
	}%
where the second inequality is established using $\bigl| \|\dcn\|_\dCS-\|\dtt\|_\dCS \bigr| \leq \|\dcn-\dtt\|_\dCS$ for any $\dcn,\dtt\in\dCS$ and the last one follows from \eqref{eq:epscomp} (b,c) and \eqref{eq:inexgp}. This proves that condition \eqref{eq:apinexcritmeas} is satisfied. 
\end{pf} 

If $\chi(\dcn^k) > 0$, condition \eqref{eq:inexgp} is fulfilled if $\eps_\mathrm{\modgrad}, \eps_\mathrm{\proj} > 0$ are small enough: Then, the left-hand sides of the inequalities are close enough to zero and the right-hand sides are close to $\min\{ \ptrconsttilde{\critmeas}\chi(\dcn^k) , \ptrconsttilde{\modgrad}\ptrrad_k\} > 0$ and $\ptrconsttilde{\proj} \chi(\dcn^k) > 0$, respectively, because $\chi_k(0) \arr \chi(\dcn^k)$ as $(\eps_\mathrm{\modgrad},\eps_\mathrm{\proj})\arr 0$ by \eqref{eq:epscomp} (b,c). 
In the case $\chi(\dcn^k) = 0$ it could happen that an adaptive algorithm for computing $\nabla\dmd_k(0)$ and the projection keeps increasing the accuracy, \iec decreasing $\eps_\mathrm{\modgrad}$ and $\eps_\mathrm{\proj}$ towards $0$, without being able to fulfill \eqref{eq:inexgp}. 
For theoretical considerations, we assume 
that the exact gradient and projection are used in this case. 
In a practical implementation, the algorithm should be stopped if $\eps_\mathrm{\modgrad}$, $\eps_\mathrm{\proj}$, and $\chi_k(0)$ are sufficiently small. 

\subsubsection*{Generalized Cauchy point}
Condition \eqref{eq:aptsdecr} will be satisfied by a generalized Cauchy point $\dsd^k_\mathrm{C}\in\dCSad-\dcn^k$, $\|\dsd^k_\mathrm{C}\|_\dCS\leq \ptrrad_k$, which is computed by a projected linesearch with an inexact, and possibly refined projection $\Phad$, cf. \cite{ziems13}. It is very important to permit an inexact projection in this procedure because then $\dCS$-grid refinement may not be necessary in every iteration. In this way, computational cost can be saved and the quality of the FE grid can be preserved by a suitable refinement method instead of adapting the refinement exactly to the projection which has to be computed. 

In the following, we assume that the inexact criticality measure is computed using the exact projection, \iec $\tilde\chi_k(0) = \chi_k(0)$. Since $\chi_k(0) > 0$ is ensured by the stopping criterion of \myrefalgo{algo:tr}, this means that $\dsd = 0$ is not stationary for \eqref{eq:aptrmodprob} when the linesearch is performed. Moreover, we can choose  $\ptrconsttilde{\proj}= 0$ in \eqref{eq:inexgp} (b). In our final implementation, this is not a drawback because the exact projection has to be computed nevertheless to evaluate the projection error. 

\begin{lemma} \label{lemma:apclsinex} 
	Given $\dcn^k\in\dCSad$, $\nabla\dmd_k(0)\in U$, and $t>0$, the direction 
	\begin{equation} 
	\dov^k(t) := \Phad(\dcg^k(t)) - \dcn^k \quad \text{ with $\dcg^k(t) = \dcn^k - t \nabla\dmd_k(0)$}
	\end{equation} 
	is a descent direction for $\dmd_k$ in $0$ in the sense that $(\nabla \dmd_k(0),\dov^k(t))_\dCS \leq - \tfrac{\ptrconst{\lsproj}}{t} \|\dov^k(t)\|_\dCS^2$, provided the inexact projection $\Phad$ satisfies 
	\begin{equation} \label{eq:apclsinex} 
	\bigr( \Phad(\dcg^k(t))-\dcg^k(t) ,   \Phad(\dcg^k(t)) - \dcn^k \bigl)_\dCS \leq (1-\ptrconst{\lsproj}) \|\dov^k(t)\|_\dCS^2
	\end{equation} 
	for some arbitrary, but fixed constant $\ptrconst{\lsproj} \in (0,1]$ and $\| \dov^k(t) \|_\dCS > 0$.
\end{lemma}

\begin{pf} 
	Writing $\dcg^k = \dcg^k(t)$ and $\dov^k = \dov^k(t)$, we estimate 
	\begin{equation} 
	\begin{split}
	t \bigl( \nabla \dmd_k(0), \dov^k \bigr)_\dCS  
	&= \bigl( \dcn^k - \dcg^k, \Phad(\dcg^k) - \dcn^k \bigr)_\dCS \\ 
	&= - \| \dov^k \|_\dCS^2 + \bigl( \Phad(\dcg^k) - \dcg^k, \Phad(\dcg^k) - \dcn^k \bigr)_\dCS 
	\leq - \ptrconst{\lsproj} \| \dov^k \|_\dCS^2.
	\end{split} 
	\end{equation}
	Due to $t > 0$, $\ptrconst{\lsproj} > 0$ and $\|\dov^k \| > 0$, $\dov^k$ is a descent direction for $\dmd_k$ in $0$.
\end{pf}

\myreflem{lemma:apclsinex} provides the computable condition \eqref{eq:apclsinex} on the approximate projection $\Phad$ to make the approximately projected negative gradient a descent direction. 
It is essentially different from \cite[\citelem 5.3]{ziems13} in the sense that we do not use any projection property of $\Phad$. If the discrete projection is used, \eqref{eq:apclsinex} is trivially fulfilled. If not, it is sufficient to compute the projection accurately enough, \iec to take $\eps_\mathrm{\proj} > 0$ small enough in \eqref{eq:epscomp} (c): Since $\Phad(\dcg^k(t)) \arr \Pad(\dcg^k(t)$ as $\eps_\mathrm{\proj} \arr 0$, the left-hand side in \eqref{eq:apclsinex} is then close enough to a non-positive real number. Furthermore, $\|\dov^k(t)\|_\dCS \arr \| \Pad(\dcg^k(t)) - \dcn^k \|_\dCS > 0$ as $\eps_\mathrm{\proj} \arr 0$. 
	The positiveness for every $t > 0$ follows from $\tilde\chi_k(0) > 0$: If there existed $t > 0$ such that $\| \Pad(\dcg^k(t)) - \dcn^k \|_\dCS = 0$, then $0\in\dCS$ would be first-order stationary for problem \eqref{eq:aptrmodprob}, which would yield $\tilde\chi_k(0) = 0$. 

\begin{df}[Armijo condition] \label{def:armijo}
	Choose the largest $t_k \in\{\ptrconm{\armfirr,k} \cdot \ptrconst{\armfac}^{j}, j\in\N_0\}$  such that 
	\vspace*{-1ex}
	\begin{equation} \label{eq:armijo}
		\text{(a) }\ 
		\dmd_k(\dov^k(t_k)) \leq \dmd_k(0) - \tfrac{\ptrconst{\lsproj}\ptrconst{\armred}}{t_k} \|\dov^k(t_k)\|_\dCS^2, \qquad 
		\text{(b) }\ \|\dov^k(t_k)\|_\dCS \leq \ptrrad_k \vspace*{-1ex}
	\end{equation}
	with two fixed parameters $\ptrconst{\armfac},\ptrconst{\armred}\in(0,1)$ are satisfied. Here, $\ptrconm{\armfirr,k}\in\R$ are constants satisfying $\ptrconst{\armfirst} \leq \ptrconm{\armfirr,k} \leq \pssn$ for all $k\in\N_0$ with some $\ptrconst{\armfirst} \in (0,\pssn]$. 
\end{df}


\begin{lemma} \label{lemma:armibound}
	If \myrefass{ass:algo} holds true and if $\dov^k(t_k)$ is computed according to \myreflem{lemma:apclsinex}, condition \eqref{eq:armijo} (a) is satisfied for all $t_k \in \bigl(0,\frac{2(1-\ptrconst{\armred})\ptrconst{\lsproj}}{\ptrconm{\dmd_k}}\bigr]$, 
	where $\ptrconm{\dmd_k} > 0$ is the Lipschitz constant of the model gradient $\nabla\dmd_k$.
\end{lemma}

\begin{pf} 
We estimate using the fundamental theorem of calculus: 
\begin{align*} 
	&\ \dmd_k(\dov^k(t_k)) - \dmd_k(0) 
	= \int_0^1{\bigl( \nabla\dmd_k(\sigma \dov^k(t_k)), \dov^k(t_k) \bigr)_\dCS \intd\sigma}  \\ 
	\leq&\ \bigl( \nabla\dmd_k(0), \dov^k(t_k) \bigr)_\dCS + \int_0^1{\bigl\| \nabla\dmd_k(\sigma \dov^k(t_k)) - \nabla \dmd_k(0) \bigr\|_\dCS \cdot \bigl\| \dov^k(t_k) \bigr\|_\dCS \intd\sigma} \\ 
	\leq&\ - \tfrac{\ptrconst{\lsproj}}{t_k} \|\dov^k(t_k)\|_\dCS^2 + \tfrac{\ptrconm{\dmd_k}}{2} \|\dov^k(t_k)\|_\dCS^2 = \bigl( - \tfrac{\ptrconst{\lsproj}}{t_k} + \tfrac{\ptrconm{\dmd_k}}{2} \bigr) \|\dov^k(t_k)\|_\dCS^2.%
\end{align*}%
In the last estimate we have used \myreflem{lemma:apclsinex} and the Lipschitz continuity of $\nabla\dmd_k$. With the given choice of $t_k$, \eqref{eq:armijo} (a) follows.
\end{pf}

To show \eqref{eq:aptsdecr}, the inexact projection has to be accurate enough during linesearch, \iec we choose two constants $\ptrconsttilde{\linesearcho},\ptrconsttilde{\linesearcht} \in(0,\infty)$ and require 
\eqref{eq:epscomp} (c) with 
\begin{equation} \label{eq:projconeps}
	\text{(a) }\ \eps_\mathrm{\proj} \leq \ptrconsttilde{\linesearcho} \|\Phad(\dcg^k(t)) - \dcn^k\|_\dCS, \qquad 
	\text{(b) }\ \eps_\mathrm{\proj} \leq \ptrconsttilde{\linesearcht} \|\Pad(\dcg^k(t)) - \dcn^k\|_\dCS.
\end{equation}%

\begin{lemma} \label{lemma:projls}
	Let \myrefass{ass:algo} hold and let $t_k$ be computed according to the Armijo condition (\myrefdef{def:armijo}), where the inexact projection $\Phad$ satisfies \eqref{eq:apclsinex} and additionally \eqref{eq:epscomp} (c) with \eqref{eq:projconeps} 
	for every $t = t_k$ tested during the Armijo linesearch. 
	Define $\ptrconst{\linesearcho} := \tfrac{1}{c_\mathrm{\proj}\ptrconsttilde{\linesearcho} + 1} \in (0,1]$ and $\ptrconst{\linesearcht} := \tfrac{1}{c_\mathrm{\proj}\ptrconsttilde{\linesearcht} + 1} \in (0,1]$. 
	Then, the trial step $\dsd^k_\mathrm{C} := \dov^k(t_k)$ fulfills condition \eqref{eq:aptsdecr} with 
	$\ptrfun{\trialstepo}(t) = \ptrconst{\trialstepo} t$, $\ptrconst{\trialstepo} = \tfrac{\ptrconst{\lsproj} \ptrconst{\linesearcho}^2 \ptrconst{\linesearcht} \ptrconst{\armred} \ptrconst{\armfac} }{\pssn}$, $\ptrfun{\trialstepo}(t) = \ptrconst{\trialstept} t$, $\ptrconst{\trialstept} = \tfrac{1}{\ptrconst{\linesearcht}\pssn}\, \min\bigl\{ \tfrac{2(1-\ptrconst{\armred})\ptrconst{\lsproj}}{\ptrconm{\dmd}} , \tfrac{\ptrconst{\armfirst}}{\ptrconst{\armfac}} \bigr\}$, and $\chi_k(0) = \tilde\chi_k(0)$. 
\end{lemma}

\begin{pf} 
	From \eqref{eq:epscomp} (c), \eqref{eq:projconeps} (a) we get that 
	\vspace*{-1ex}
	\begin{equation} \label{eq:projcond} 
	\begin{split}
	\ptrconst{\linesearcho} \|\Pad(\dcg^k(t))-\dcn^k\|_\dCS 
	\leq&\ \ptrconst{\linesearcho}  \|\Pad(\dcg^k(t))-\Phad(\dcg^k(t))\|_\dCS + \ptrconst{\linesearcho} \|\Phad(\dcg^k(t)) - \dcn^k\|_\dCS \\ 
	\leq&\ 
	\ptrconst{\linesearcho} (c_\mathrm{\proj}\ptrconsttilde{\linesearcho} + 1)
	\|\Phad(\dcg^k(t))-\dcn^k\|_\dCS = \|\dov^k(t)\|_\dCS
	\end{split}
	\end{equation}
	for every tested $t=t_k$. 
	Using 
	\begin{equation} \label{eq:projmon}
	\tfrac{1}{t} \|\Pad(\dcg^k(t))-\dcn^k\|_\dCS \geq \tfrac{1}{\pssn} \tilde\chi_k(0) 
	\end{equation} 
	for \hili{$t \leq \pssn$} by \cite[\citelem 1.10\,(e)]{hinzeoptpde}, 
	\eqref{eq:armijo} (a), and \eqref{eq:projcond}, we conclude  that
	\begin{equation} \label{eq:predestpre}
	\begin{split}
	\pred_k &= \dmd_k(0) - \dmd_k(\dov^k(t_k)) \geq \tfrac{\ptrconst{\lsproj}\ptrconst{\armred}}{t_k} \|\dov^k(t_k)\|_\dCS^2 \\ 
	&\geq \tfrac{\ptrconst{\lsproj}\ptrconst{\armred}\ptrconst{\linesearcho}}{t_k} \|\Pad(\dcg^k(t_k))-\dcn^k\|_\dCS \, \|\dov^k(t_k) \|_\dCS   
	\geq \tfrac{\ptrconst{\lsproj}\ptrconst{\armred}\ptrconst{\linesearcho}}{\pssn} \tilde \chi_k(0) \, \|\dov^k(t_k) \|_\dCS
	\end{split}
	\end{equation}
	holds by $t_k \leq \ptrconm{\armfirr,k} \leq \pssn$. \\ 
	Now consider the case that $t_k$ found by the standard projected Armijo linesearch for \eqref{eq:armijo} (a) already satisfies \eqref{eq:armijo} (b). Thus, \myreflem{lemma:armibound} can be applied and \hili{$t_k \geq \min\bigl\{\tfrac{2(1-\ptrconst{\armred})\ptrconst{\lsproj}\ptrconst{\armfac}}{\ptrconm{\dmd_k}}, \ptrconm{\armfirr,k}\bigr\}$} holds. From \eqref{eq:predestpre}, \eqref{eq:projcond}, and \eqref{eq:projmon} it now follows that 
	\begin{equation*}
	\begin{split}
	\pred_k &\geq \tfrac{\ptrconst{\lsproj}\ptrconst{\armred}\ptrconst{\linesearcho}}{\pssn} \tilde \chi_k(0) \, \tfrac{\ptrconst{\linesearcho} t_k}{\pssn} \tilde \chi_k(0) 
	\geq \tfrac{\ptrconst{\lsproj}\ptrconst{\armred}\ptrconst{\linesearcho}}{\pssn} \tilde \chi_k(0) \, 
	\min\bigl\{\tfrac{2(1-\ptrconst{\armred})\ptrconst{\lsproj}\ptrconst{\armfac}}{\ptrconm{\dmd_k}}, \ptrconm{\armfirr,k}\bigr\} \, \tfrac{\ptrconst{\linesearcho}}{\pssn} \tilde \chi_k(0) \\ 
	&= \tfrac{\ptrconst{\lsproj} \ptrconst{\linesearcho}^2 \ptrconst{\linesearcht} \ptrconst{\armred} \ptrconst{\armfac} }{\pssn} \tilde\chi_k(0) \, \tfrac{1}{\ptrconst{\linesearcht}\pssn}\min\bigl\{ \tfrac{2(1-\ptrconst{\armred})\ptrconst{\lsproj}}{\ptrconm{\dmd}} , \tfrac{\ptrconst{\armfirst}}{\ptrconst{\armfac}} \bigr\} \tilde\chi_k(0) \\ 
	&= \ptrfun{\trialstepo}(\tilde \chi_k(0)) \, \ptrfun{\trialstept}(\tilde \chi_k(0))
	\geq \ptrfun{\trialstepo}(\tilde \chi_k(0)) \, \min\{\ptrfun{\trialstept}(\tilde \chi_k(0)) , \ptrrad_k\}.
	\end{split} 
	\end{equation*}
	In the case that the standard search for \eqref{eq:armijo} (a) does not yield $t_k$ satisfying \eqref{eq:armijo} (b), $t_k$ has to be decreased further. It follows that $\bigl\|\dov^k\bigl(\tfrac{t_k}{\ptrconst{\armfac}}\bigr) \bigr\|_\dCS > \ptrrad_k$. \\ 
	In analogy to \eqref{eq:projcond} we can conclude from \eqref{eq:epscomp} (c), \eqref{eq:projconeps} (b) that 
	\begin{equation} \label{eq:projcone}
	\ptrconst{\linesearcht} \|\dov^k(t) \|_\dCS = \ptrconst{\linesearcht} \|\Phad(\dcg^k(t))-\dcn^k\|_\dCS \leq \|\Pad(\dcg^k(t))-\dcn^k\|_\dCS
	\end{equation}
	for every tested $t = t_k$.
	With \eqref{eq:projcond}, \cite[\citelem 1.10\,(e)]{hinzeoptpde}, and \eqref{eq:projcone} we obtain
	\begin{equation} \label{eq:pklowerbound}
	\begin{split} 
	\|\dov^k(t_k) \|_\dCS &\geq \ptrconst{\linesearcho} \|\Pad(\dcg^k(t_k))-\dcn^k\|_\dCS 
	\geq \ptrconst{\linesearcho} \ptrconst{\armfac} \| \Pad(\dcg^k(\tfrac{t_k}{\ptrconst{\armfac}})) - \dcn^k \|_\dCS \\  
	&\geq \ptrconst{\linesearcho} \ptrconst{\linesearcht} \ptrconst{\armfac} \| \dov^k(\tfrac{t_k}{\ptrconst{\armfac}}) \|_\dCS > \ptrconst{\linesearcho} \ptrconst{\linesearcht} \ptrconst{\armfac} \ptrrad_k.
	\end{split}
	\end{equation} 
	Hence, by \eqref{eq:predestpre}, we get 
	\begin{equation} 
	\begin{split}
	\pred_k &\geq \tfrac{\ptrconst{\lsproj}\ptrconst{\armred}\ptrconst{\linesearcho}}{\pssn} \tilde \chi_k(0) \,   \|\dov^k(t_k) \|_\dCS > \tfrac{\ptrconst{\lsproj}\ptrconst{\armred}\ptrconst{\linesearcho}}{\pssn} \tilde \chi_k(0) \, \ptrconst{\linesearcho} \ptrconst{\linesearcht} \ptrconst{\armfac} \ptrrad_k  \\ 
	&= \ptrfun{\trialstepo}(\tilde \chi_k(0)) \, \ptrrad_k \geq \ptrfun{\trialstepo}(\tilde \chi_k(0)) \, \min\{\ptrfun{\trialstept}(\tilde \chi_k(0)) , \ptrrad_k\}.
	\end{split}
	\end{equation}
	Therefore, in both cases, \eqref{eq:aptsdecr} is satisfied with $\chi_k(0) = \tilde \chi_k(0)$. 
\end{pf}

To guarantee \eqref{eq:projconeps} (b), we have to compute the exact projection or a suitable lower bound for $\|\Pad(\dcg^k(t)) - \dcn^k\|_\dCS$. 
Again, condition \eqref{eq:projconeps} can be satisfied by taking $\eps_\mathrm{\proj} > 0$ small enough because the right-hand side is then sufficiently close to $\min\{ \ptrconsttilde{\linesearcho}, \ptrconsttilde{\linesearcht}\} \|\Pad(\dcg^k(t)) - \dcn^k\|_\dCS > 0$. 
\begin{rem} \label{rem:linesearch} \ 
	\begin{itemize} 
		\item The proof of \myreflem{lemma:projls} shows that \eqref{eq:projconeps} (b) can be dropped during the linesearch for \eqref{eq:armijo} (a). 
		\item If \eqref{eq:projconeps} (a) holds with $\ptrconsttilde{\linesearcho} \in (0,\tfrac{1}{c_\mathrm{\proj}})$, \eqref{eq:projconeps} (b) follows with $\ptrconsttilde{\linesearcht} = \frac{1}{1 - c_\mathrm{\proj}\ptrconsttilde{\linesearcho}}\in(0,1]$: 
\begin{align*} 
&\ \|\Pad(\dcg^k(t))-\Phad(\dcg^k(t))\|_\dCS \ \leq c_\mathrm{\proj} \ptrconsttilde{\linesearcho} \|\Phad(\dcg^k(t)) - \dcn^k\|_\dCS \\ 
\leq&\ c_\mathrm{\proj} \ptrconsttilde{\linesearcho} \bigl(\|\Phad(\dcg^k(t))-\Pad(\dcg^k(t))\|_\dCS +  \|\Pad(\dcg^k(t)) - \dcn^k\|_\dCS \bigr)
\end{align*}
yields the result. For this purpose, the constant $c_\mathrm{\proj}$ has to be known. We follow this strategy in our implementation, where the projection error can be computed exactly. 
		\item \eqref{eq:projconeps} (b) can be dropped if the discrete projection $\Phad$ onto $\dCSad\cap\dCSh$ is used (cf. \cite{ziems13}) since then 
		\(\|\dov^k(t_k)\|_\dCS \geq \ptrconst{\armfac} \|\dov^k(\tfrac{t_k}{\ptrconst{\armfac}})\|_\dCS \) holds by the projection property of $\Phad$, which we do not assume in general, and then replaces \eqref{eq:pklowerbound}. The constants in $\ptrfun{\trialstepo}$ and $\ptrfun{\trialstept}$ change accordingly. 
		\item 
		Given $\ptrconst{\armfirst}\in(0,\pssn]$ and $\ptrconst{\linesearcht}$, we choose 
		\(
		\ptrconm{\armfirr,k} := \max\{ \ptrconst{\armfirst} , \min\{ \pssn , \tfrac{\ptrconst{\linesearcht}\ptrrad_k}{\|\nabla\dmd_k(0)\|_\dCS} \}\} 
		\)
		in the Armijo condition because with $t_k \leq \tfrac{\ptrconst{\linesearcht}\ptrrad_k}{\|\nabla\dmd_k(0)\|_\dCS}$, which is not always ensured by the choice of $\ptrconm{\armfirr,k}$, and \eqref{eq:projcone} we obtain
		\begin{align*} 
		\|\dov^k(t_k)\|_\dCS &\leq \tfrac{1}{\ptrconst{\linesearcht}} \| \Pad(\dcn^k - t_k \nabla\dmd_k(0)) - \dcn^k \|_\dCS \\ 
		&= \tfrac{1}{\ptrconst{\linesearcht}} \| \Pad(\dcn^k - t_k \nabla\dmd_k(0)) - \Pad(\dcn^k) \|_\dCS \leq \tfrac{t_k}{\ptrconst{\linesearcht}} \|\nabla\dmd_k(0)\|_\dCS \leq \ptrrad_k,
		\end{align*}
		which is exactly \eqref{eq:armijo} (b). Note that this choice of $t_k$ is not necessary 
		for \eqref{eq:armijo} (b). This observation yields, together with \myreflem{lemma:armibound}, that the projected Armijo linesearch terminates after finitely many times decreasing $t_k$. 
	\end{itemize}
\end{rem}

Based on the generalized Cauchy point $\dsd^k_\mathrm{C}$ we get simple criterion for \eqref{eq:aptsdecr}:
\begin{lemma}[Fraction of generalized Cauchy decrease] 
	Let $\dsd^k_\mathrm{C}$ be computed according to \myreflem{lemma:projls} and let $\dsd^k\in \dCSad-\dcn^k$ satisfy 
	\begin{equation} 
	\dmd_k(0) - \dmd_k(\dsd^k) \geq \ptrconst{\cauchydecr} (\dmd_k(0) - \dmd_k(\dsd^k_\mathrm{C}))
	\end{equation}	
	with some $\ptrconst{\cauchydecr} \in (0,1]$. 
	Then, $\dsd^k$ satisfies \eqref{eq:aptsdecr} with  $\chi_k(0) = \tilde\chi_k(0)$ and 
	\[ \ptrfun{\trialstepo}(t) := \tfrac{\ptrconst{\cauchydecr} \ptrconst{\lsproj} \ptrconst{\linesearcho}^2 \ptrconst{\linesearcht} \ptrconst{\armred} \ptrconst{\armfac} }{\pssn} t, \qquad \ptrfun{\trialstept}(t) := \tfrac{1}{\ptrconst{\linesearcht}\pssn}\cdot \min\bigl\{ \tfrac{2(1-\ptrconst{\armred})\ptrconst{\lsproj}}{\ptrconm{\dmd}} , \tfrac{\ptrconst{\armfirst}}{\ptrconst{\armfac}} \bigr\} t. \]
\end{lemma}
\begin{pf} 
	From \myreflem{lemma:projls} we know that $\dsd^k_\mathrm{C}$ satisfies \eqref{eq:aptsdecr} with 
	\[ \ptrfun{\trialstepo}(t) := \tfrac{\ptrconst{\lsproj} \ptrconst{\linesearcho}^2 \ptrconst{\linesearcht} \ptrconst{\armred} \ptrconst{\armfac} }{\pssn} t, \qquad \ptrfun{\trialstept}(t) := \tfrac{1}{\ptrconst{\linesearcht}\pssn}\cdot \min\bigl\{ \tfrac{2(1-\ptrconst{\armred})\ptrconst{\lsproj}}{\ptrconm{\dmd}} , \tfrac{\ptrconst{\armfirst}}{\ptrconst{\armfac}} \bigr\} t, \] 
	and $\chi_k(0) = \tilde\chi_k(0)$. The stated result follows immediately. 
\end{pf}

\subsubsection*{Computed reduction} 
The computed reduction is only evaluated as long as \hili{$\chi_k(0)$ is positive}, which is ensured by the stopping criterion of \myrefalgo{algo:tr}. Then the predicted reduction $\pred_k$ is positive by \eqref{eq:aptsdecr}. 
The inequality \eqref{eq:apinexred} can be reduced to a bound on the inexact objective function evaluation: 
\begin{lemma} \label{lemma:inexof}
	Let \eqref{eq:epscomp} (a) hold for all $\dcn\in\{\dcn^k, \dcn^k+\dsd^k\}$ with 
	\[ \eps_\mathrm{\objfun} \leq \ptrconsttilde{\objfun}(\pcdc \min\{ \pred_k , \ptrfs_k \})^{\mathfrak{e}_\mathrm{\objfun}} > 0, \]
	where $\ptrconsttilde{\objfun} > 0$, $\mathfrak{e}_\mathrm{\objfun} > 1$ are chosen constants. Then, condition \eqref{eq:apinexred} holds with $\ptrfun{\compred}(t) = 2c_\mathrm{\objfun}\ptrconsttilde{\objfun}t^{\mathfrak{e}_\mathrm{\objfun}}$. 
\end{lemma} 
\begin{proof} 
	Using the definitions \eqref{eq:apdefred}, \eqref{eq:apinexred} follows from 
	\[
	| \ared_k - \cred_k | \leq |\dRF(\dcn^k) - \dRF_k(\dcn^k)| + |\dRF_k(\dcn^k + \dsd^k) - \dRF(\dcn^k + \dsd^k)|. \qquad\qed
	\]
\end{proof} 

\section{Error estimation procedure}
\label{sec:errestdet}

We 
apply \myrefalgo{algo:tr} to the example from \myrefsec{sec:probdet}. 
To ensure global convergence, 
error estimates of the form \eqref{eq:epscomp} have to be fulfilled. We discuss how they can be ensured for the objective function \eqref{eq:eedof} and the state equation \eqref{eq:eedse}. 
The index $k$ denoting the iteration number in the algorithm 
is skipped for readability purposes in this section as far as possible. 

\subsection{Model gradient error} The model gradient is computed by the adjoint approach with inexact solutions $\tilde\dst$ and $\tilde\das$ of the state and the adjoint equation, respectively. 
Let $\dst = \dCSmap(\dcn)\in\dSS$ be the exact state solving $\dSE(\dCSmap(\dcn),\dcn) = 0$ and let $\tilde\dst\in\dSS$ be an inexact solution. 
The perturbed adjoint equation reads 
\begin{equation} \label{eq:pertadj} 
\dSE_\dst(\tilde\dst,\dcn)^* \hat\das = - \dOF_\dst(\tilde\dst,\dcn). 
\end{equation} 
Its exact solution is denoted by $\hat\das$ and its inexact solution by $\tilde\das$, whereas $\das$ is the exact adjoint state solving 
\begin{equation} \label{eq:exadj} 
\dSE_\dst(\dst,\dcn)^* \das = - \dOF_\dst(\dst,\dcn). 
\end{equation} 

\begin{theorem} \label{thm:mgerr}
	Let $\dOF:\dSS\times\dCS\arr\R$ be defined as in \eqref{eq:eedof}, let $\dSE:\dSS\times\dCS\arr\dDS$ be as in \eqref{eq:eedse}, and let $\dcn\in\dCS$ and  $\tilde\dst,\tilde\das\in\dSS$ be given. Moreover, let $\dst\in\dSS$ be the exact solution of $\dSE(\dst,\dcn) = 0$ and let $\das\in\dSS$ and $\hat\das\in\dSS$ be the exact solutions of \eqref{eq:exadj} and \eqref{eq:pertadj}, respectively. 
	\\ 
	Choosing $\dmd$ such that $\dmd'(0) = \dSE_\dcn(\tilde\dst,\dcn)^* \tilde\das +  \dOF_\dcn(\tilde\dst,\dcn)$, it then holds that 
	\begin{equation} \label{eq:mgradest} 
	\begin{split} 
	\hili{\| \dmd'(0) - \dRF'(\dcn) \|_{\dCS^*} \leq} &\ \hili{\|\dCO^*(\hat\das-\tilde\das)\|_{\dCS^*}  
		+ \tfrac{1}{\cfnl} \|\dCO\|_{\lin(\dCS,\dDS)} \|\dSD\|_{\lin(\dSS,\dWS)} 
		\bigl( \|\dSD(\dst-\tilde\dst)\|_{\dWS}}  \\ 
	&\ \hili{+ \tfrac{1}{\cfnl} \| \dNO'(\tilde\dst) - \dNO'(\dst)\|_{\lin(\dSS,\dDS)} (\|\dSD\tilde\dst - \dds\|_{\dWS} + \|\dSD(\dst-\tilde\dst)\|_{\dWS}) \bigr)}. 
	\end{split} 
	\end{equation}
\end{theorem} 
\begin{pf}
	From the choice of $\dmd'(0)$ and \eqref{eq:exadj} we obtain using that $\dSE_\dcn \equiv -\dCO$ and that $\dOF_\dcn$ is independent of $\dst$: 
	\begin{equation} \label{eq:modgradest} 
	\begin{split}
	\| \dmd'(0) - \dRF'(\dcn) \|_{\dCS^*} &=  \| \dSE_\dcn(\tilde\dst,\dcn)^* \tilde\das - \dSE_\dcn(\dst,\dcn)^* \das  + \dOF_\dcn(\tilde\dst,\dcn) - \dOF_\dcn(\dst,\dcn) \|_{\dCS^*} \\ 
	&= 
	\| \dCO^* (\das - \tilde\das) \|_{\dCS^*} 
	\leq \| \dCO^*(\das - \hat \das )\|_{\dCS^*} + \| \dCO^*(\hat \das -  \tilde\das)\|_{\dCS^*}. 
	\end{split} 
	\end{equation}
	
	
	The monotonicity of $\dNO$ yields the monotonicity of $\dNO'(\dst)$ for every $\dst\in\dSS$ and thus the strong monotonicity of $\dLO^* + \dNO'(\dst)^*$. Therefore, 
	both equations \eqref{eq:pertadj} and \eqref{eq:exadj} are uniquely solvable and we can compute 
	\begin{equation} \label{eq:adjerr}
	\begin{split} 
	\hat\das - \das =&\ - \dSE_\dst(\tilde\dst,\dcn)^{-*}\dOF_\dst(\tilde\dst,\dcn) + \dSE_\dst(\dst,\dcn)^{-*}\dOF_\dst(\dst,\dcn) \\ 
	=&\ \dSE_\dst(\tilde\dst,\dcn)^{-*}(\dOF_\dst(\dst,\dcn) - \dOF_\dst(\tilde\dst,\dcn)) + (\dSE_\dst(\dst,\dcn)^{-*} - \dSE_\dst(\tilde\dst,\dcn)^{-*})\dOF_\dst(\tilde \dst,\dcn) \\ 
	&\ + (\dSE_\dst(\dst,\dcn)^{-*} - \dSE_\dst(\tilde\dst,\dcn)^{-*})( \dOF_\dst(\dst,\dcn) - \dOF_\dst(\tilde \dst,\dcn)).
	\end{split} 
	\end{equation} 
	
	With \eqref{eq:eedof} and \eqref{eq:eedse}, the perturbed adjoint equation \eqref{eq:pertadj} reads 
	\begin{equation} \label{eq:pertadjcon} 
	\dSE_\dst(\tilde\dst,\dcn)^*\das =	\dLO^* \das + \dNO'(\tilde\dst)^*\das = - \dSD^*(\dSD\tilde\dst - \dds) = -\dOF_\dst(\tilde\dst,\dcn). 
	\end{equation} 
	Compared to the exact adjoint equation \eqref{eq:exadj}, the error in the right-hand side is 
	\begin{equation} \label{eq:adjrserr}
	\dOF_\dst(\dst,\dcn) - \dOF_\dst(\tilde \dst,\dcn) = \dSD^*\dSD(\dst-\tilde\dst).
	\end{equation}
	
	
	For the estimation of the error caused by the approximate left-hand side operator, 
	we introduce for $\tilde\drs\in\dSS^*$ the unique solutions $\dts,\tilde\dts\in\dSS$ of the equations 
	\[ 
	\dLO^*\dts + \dNO'(\dst)^*\dts = \tilde\drs,  \qquad
	\dLO^*\tilde\dts + \dNO'(\tilde\dst)^*\tilde\dts = \tilde\drs, 
	\]
	respectively. We have $\dts-\tilde\dts = (\dSE_\dst(\dst,\dcn)^{-*} - \dSE_\dst(\tilde\dst,\dcn)^{-*})\tilde\drs$. Using the monotonicity of $\dNO'(\dst)$ and the strong monotonicity of $\dLO$ with constant $\cfnl$, we estimate: 
	\begin{align*} 
	\cfnl \| \dts - \tilde\dts \|_\dSS^2 &\leq \dupai{\dts-\tilde\dts}{ \dLO(\dts-\tilde\dts)}{\dSS} \leq \dupai{\dts-\tilde\dts}{ (\dLO + \dNO'(\dst))(\dts-\tilde\dts)}{\dSS} \\
	&= \dupa{\dLO^*\dts-\dLO^*\tilde\dts + \dNO'(\dst)^*\dts - \dNO'(\dst)^*\tilde\dts}{\dts-\tilde\dts}{\dSS} \\
	&= \dupa{\tilde\drs -\dLO^*\tilde\dts - \dNO'(\tilde\dst)^*\tilde\dts + \dNO'(\tilde\dst)^*\tilde\dts - \dNO'(\dst)^*\tilde\dts}{\dts-\tilde\dts}{\dSS} \\
	&= \dupa{(\dNO'(\tilde\dst) - \dNO'(\dst))^*\tilde\dts}{\dts-\tilde\dts}{\dSS} 
	\leq \| (\dNO'(\tilde\dst) - \dNO'(\dst))^*\tilde\dts \|_{\dSS^*} \| \dts-\tilde\dts\|_\dSS.
	\end{align*}  
	This results in 
	\begin{equation} \label{eq:stinflest}
	\begin{split}
	\|(\dSE_\dst(\dst,\dcn)^{-*} - \dSE_\dst(\tilde\dst,\dcn)^{-*})\tilde\drs\|_\dSS &\leq \tfrac{1}{\cfnl} \| (\dNO'(\tilde\dst) - \dNO'(\dst))^*\tilde\dts \|_{\dSS^*} \\ &\leq \tfrac{1}{\cfnl^2} \| \dNO'(\tilde\dst) - \dNO'(\dst)\|_{\lin(\dSS,\dSS^*)}  \|\tilde\drs \|_{\dSS^*}, 
	\end{split} 
	\end{equation} 
	where the last estimate is due to the strong monotonicity of $\dLO^* + \dNO'(\tilde\dst)^*$. 
	Inserting \eqref{eq:adjrserr} into \eqref{eq:adjerr} and using \eqref{eq:stinflest}, we obtain (again using strong monotonicity):
	\begin{equation} \label{eq:exadjest} 
	\begin{split} 
	\| \hat\das - \das \|_\dSS 
	\leq &\tfrac{1}{\cfnl} \| \dSD^*\dSD(\dst-\tilde\dst) \|_{\dDS} \\ 
	&
	\quad + \tfrac{1}{\cfnl^2} \|\dNO'(\tilde\dst) - \dNO'(\dst)\|_{\lin(\dSS,\dDS)}\bigl(\|\dSD^*(\dSD\tilde\dst - \dds) \|_\dDS + \| \dSD^*\dSD(\dst-\tilde\dst) \|_\dDS\bigr). 
	\end{split} 
	\end{equation} 
	Combining this and \eqref{eq:modgradest} results in \eqref{eq:mgradest}.
\end{pf} 

To bound the gradient error, we therefore have to control the error $\|\dCO^*(\hat\das-\tilde\das)\|_{\dCS^*}$ caused by the inexact solution of the perturbed adjoint equation \eqref{eq:pertadj}. If, \egc $\dCO \equiv \embed:L^2(\dom)\hookrightarrow H^{-1}(\dom)$, it is sufficient to control the adjoint state error in the $L^2(\dom)$-norm. This is no longer true if a boundary control problem is considered. We will therefore estimate $\|\dCO^*(\hat\das-\tilde\das)\|_{\dCS^*} \leq \| \dCO \|_{\lin(\dCS,\dDS)} \|\hat\das-\tilde\das\|_{\dSS}$ and control the error in the $\dSS$-norm.
Another reason for this is that a posteriori error estimation techniques
that provide an improved estimate of the $L^2(\dom)$-error require the PDE solution
to have $H^2(\dom)$-regularity, see, \egc \cite[\citesec 2.4]{ainsworth}. This cannot be guaranteed if the coefficient function $\cfn$ in the definition \eqref{eq:pdefuna} of the operator $\dLO$ is only $L^\infty(\dom)$-regular, \iec it can contain jumps along edges for example, or if the domain $\dom$ is non-convex. 

Moreover, we have to control the errors $\|\dSD(\dst-\tilde\dst)\|_{\dWS}$ or even $\|\dSD^*\dSD(\dst-\tilde\dst) \|_\dDS$, see \eqref{eq:exadjest}, and $\| \dNO'(\tilde\dst) - \dNO'(\dst)\|_{\lin(\dSS,\dDS)}$ introduced by the inexact solution of the state equation. Again, if, \egc $\dSD\equiv \embed: H^1_0(\dom)\hookrightarrow L^2(\dom)$, it is sufficient to control the state error in the $L^2(\dom)$-norm, which is no longer true if we have a problem with, \egc boundary observation.
If $\dNO'$ is locally Lipschitz continuous \wrt $\dst$, we can  bound $\| \dNO'(\tilde\dst) - \dNO'(\dst)\|_{\lin(\dSS,\dDS)} \leq c_{\dNO'} \|\tilde \dst - \dst\|_\dSS$. Then we need the state error in the stronger $Y$-norm. 
 For the example from \myrefsec{subsec:pdeex}, the local Lipschitz constant can be bounded as follows: 
\begin{lemma} \label{lemma:nlestdet} 
	Let $\dNO:\dSS\arr\dDS$ be defined as in \eqref{eq:pdefuna} and let $\dnl:\R\arr\R$ be increasing, twice continuously differentiable, and fulfilling \eqref{eq:phiddgrowth}. 
	Then we have that
	\begin{equation*} 
	\begin{split} 
	&{}\ 
	\| \dNO'(\tilde\dst) - \dNO'(\dst)\|_{\lin(\dSS,\dDS)} \\
	\leq &{}\ 
	c_{\ep}^3 \Bigl( a''_{\dnl}\,\lambda(\dom)^{(\ep-3)/\ep} + c''_{\dnl}c_\ep^{\ep-3} \, \bigl( \| \tilde\dst \|_{\dSS} + \| \dst - \tilde\dst \|_{\dSS} \bigr)^{\ep -3} \Bigr) \|\dst - \tilde\dst\|_{\dSS},
	\end{split}
	\end{equation*} 
	where $\lambda$ is the Lebesgue measure on $\dom$ and $c_\ep>0$ is the Sobolev constant such that $\|\dst\|_{L^\ep(\dom)} \leq c_\ep \|\dst\|_{H^1_0(\dom)}$ holds for every $\dst\in\dSS$. 
\end{lemma}
\begin{pf} 
	We have that $\dupa{\dNO'(\dst)\dts}{\tilde\dts}{\dSS} = \int_\dom{\dnl'(\dst)\dts\tilde\dts\intd x}$ for $\dst,\dts,\tilde\dts\in\dSS$. 
	Thus, using \eqref{eq:phiddgrowth}, we can estimate with $\er_i\in[1,\infty]$  ($i\in\{1,2,3,4,5\}$), $\frac{1}{\er_1} + \frac{1}{\er_2} + \frac{1}{\er_3} = 1$, $\frac{1}{\er_4} + \frac{1}{\er_5} = \frac{1}{\er_1}$, and  $\er_4(\ep-3)\geq 1$ (to be specified later), and writing $\tilde\ep = \ep-3$: 
	\begin{equation*} 
	\begin{split}
	&\ | \dupa{(\dNO'(\dst) - \dNO'(\tilde\dst))\dts}{\tilde\dts}{\dSS} | 
	\leq 
	\|\dnl'(\dst) - \dnl'(\tilde\dst)\|_{L^{\er_1}(\dom)} \|\dts\|_{L^{\er_2}(\dom)} \|\tilde\dts\|_{L^{\er_3}(\dom)} \\
	\leq&\ \textstyle\int_0^1{\|\dnl''(\tilde\dst + \tau(\dst - \tilde\dst) )(\dst - \tilde\dst)\|_{L^{\er_1}(\dom)}\intd \tau}\, \|\dts\|_{L^{\er_2}(\dom)} \|\tilde\dts\|_{L^{\er_3}(\dom)} \\
	\leq&\ \Bigl( a''_{\dnl}\, \lambda(\dom)^{1/\er_4} + c''_{\dnl}\, \sup_{\tau\in[0,1]}{\| \tilde\dst + \tau(\dst-\tilde\dst)\|_{L^{\er_4\tilde\ep}(\dom)}^{\tilde\ep}} \Bigr) 
	\|\dst - \tilde\dst\|_{L^{{\er_5}}(\dom)} \|\dts\|_{L^{\er_2}(\dom)} \|\tilde\dts\|_{L^{\er_3}(\dom)} \\
	\leq&\ c_{\er_2} c_{\er_3} \Bigl( a''_{\dnl}\, \lambda(\dom)^{1/\er_4} + c''_{\dnl} \, \bigl( \max\{ \| \dst \|_{L^{\er_4\tilde\ep}(\dom)}, \| \tilde\dst \|_{L^{\er_4\tilde\ep}(\dom)} \} \bigr)^{\tilde\ep} \Bigr) 
	\|\dst - \tilde\dst\|_{L^{\er_5}(\dom)} \|\dts\|_{\dSS} \|\tilde\dts\|_{\dSS}, 
	\end{split}
	\end{equation*} 
	where $c_{\hat\er}$ is the constant from the Sobolev embedding $\dSS = H^1_0(\dom) \hookrightarrow L^{\hat\er}(\dom)$ with adequately chosen $\hat\er\in[1,\infty)$ or $\hat\er\in[1,6]$ dependent on $n$. Choosing $\er_2 = \er_3 = \tilde\er$ with  $\tilde \er \in (2,\infty)$ for $n=2$ and $\tilde\er\in(2,6]$ for $n=3$, $\er_5 = \frac{\tilde\er(\ep-2)}{\tilde\er-2} = \ep-2 + \frac{2(\ep-2)}{\tilde\er - 2} > p-2 > 1$, and $\er_4 = \frac{\er_5}{\tilde\ep} > 1 + \frac{1}{\ep-3}$, this gives 
	\begin{equation*} 
	\begin{split}
	&\ 
	\| \dNO'(\dst) - \dNO'(\tilde\dst) \|_{\lin(\dSS,\dSS^*)} \\ 
	\leq &\ 
	c_{\tilde\er}^2 \Bigl( a''_{\dnl}\,\lambda(\dom)^{\tilde\ep/\er_5} + c''_{\dnl} \, \bigl( \max\{ \| \dst \|_{L^{\er_5}(\dom)}, \| \tilde\dst \|_{L^{\er_5}(\dom)} \} \bigr)^{\tilde\ep} \Bigr) \|\dst - \tilde\dst\|_{L^{\er_5}(\dom)}.  
	\end{split} 
	\end{equation*}
	The concrete choice $\tilde\er = \ep$ 
	(giving $\er_5 = \ep$, $\er_4 = \frac{\ep}{\ep-3}$) and the Sobolev embedding $\dSS \hookrightarrow L^\ep(\dom)$  yield the result stated in the lemma. 
\end{pf} 


\subsection{Projection error} 
In order to successfully apply \myrefprop{prop:inexproj} 
and to implemented the projected linesearch,
a projection error bound 
\eqref{eq:epscomp} (c) is needed. 
In many cases, such as a finite dimensional control space $\dCS = \R^{n_\dcn}$ and a simple feasible set (\egc a box), or the space $\dCS = L^2(\domc)$ with $\domc$ being a measurable subset of $\dom$ or $\dbd$ and a norm ball constraint, the projection can be computed exactly. The same holds true for $\dCS = L^2(\domc)$ and $\dCSad := \{\dcn\in \dCS: \dlb \leq \dcn \leq \dub \text{ \almev{}}\}$ with $\dlb<\dub\in\R$ and a discretization by piecewise constant functions. 
In contrast, if piecewise linear FE functions are used, one would like to compute an approximate projection by pointwisely projecting the nodal function values onto the box. Then, an error occurs on the elements, where the function crosses a bound. This element-wise error can be computed exactly \cite{ziems13} and can be reduced by refining the elements with the largest error contribution. In our implementation, we pick as many triangles as needed to cover a certain amount $\vartheta_\Proj\in (0,1)$ of the total error, more concretely  $\vartheta_\Proj = 30\%$.

\subsection{Objective function evaluation error}
We assume that the inexact reduced objective function $\dRF_k$ is evaluated using an inexact solution $\tilde\dst\in\dSS$ of the state equation, \iec $\dRF(\dcn) = \dOF(\dCSmap(\dcn),\dcn)$ and $\dRF_k(\dcn) = \dOF(\tilde\dst,\dcn)$ for some $\tilde\dst\in\dSS$. 
To derive \eqref{eq:epscomp} (a), 
we have to bound $|\dRF(\dcn) - \dRF_k(\dcn)| = |\dOF(\dst,\dcn) - \dOF(\tilde\dst,\dcn) |$ for $\dcn\in\dCS$, where $\dst = \dCSmap(\dcn)$ is the exact solution of the state equation. If $\dOF$ is locally Lipschitz continuous \wrt $\dst$, it holds that $|\dOF(\dst,\dcn) - \dOF(\tilde\dst,\dcn)| \leq c_\dOF \|\dst-\tilde\dst\|_\dSS$, and for error estimation we have to estimate the error in the computed state and possibly the local Lipschitz constant $c_\dOF$. For a tracking-type objective function, we have a more explicit estimate: 

\begin{proposition} \label{prop:inexoftt}
	Let $\dOF:\dSS\times\dCS\arr\R$ be of tracking type form \eqref{eq:eedof} and let $\dst,\tilde\dst\in\dSS$, $\dcn\in\dCS$ be given.  
	Then the following estimate holds true: 
	\begin{equation} \label{eq:ofest}
	|\dOF(\dst,\dcn) - \dOF(\tilde\dst,\dcn)| \leq \tfrac12 \| \dSD(\dst-\tilde\dst) \|_\dWS^2 + \| \dSD\tilde\dst - \dds \|_\dWS  \| \dSD(\dst-\tilde\dst) \|_\dWS.
	\end{equation}
\end{proposition} 
\begin{proof} 
	The estimate \eqref{eq:ofest} follows from 
	\begin{align*} \
	\dOF(\dst,\dcn) - \dOF(\tilde\dst,\dcn) &= \tfrac12 \| \dSD \dst - \dSD\tilde\dst + \dSD\tilde\dst - \dds \|_\dWS^2 - \tfrac12 \| \dSD \tilde\dst - \dds \|_\dWS^2 \\ 
	&= \tfrac12 \|\dSD (\dst - \tilde \dst) \|_\dWS^2 + (\dSD(\dst-\tilde\dst), \dSD\tilde\dst - \dds)_\dWS. \qquad\qed
	\end{align*} 
\end{proof} 

We see that we have to estimate the error $\|\dSD(\dst-\tilde\dst)\|_\dWS \leq \|\dSD\|_{\lin(\dSS,\dWS)}\|\dst - \tilde\dst\|_\dSS$, which again reduces to the question of state error estimation. 
We remark that
an alternative to the estimate given in \myrefprop{prop:inexoftt} would be the dual-weighted-residual
(DWR) method \cite{rannacherbecker01}, which is well-suited for the estimation of the error in the
objective function of an optimal control problem. To remain focused,
we do not expand on DWR or other alternative error estimation techniques here.

In conclusion, we have to control the errors in the inexact state and adjoint state as well as the error caused by the inexact projection to ensure \eqref{eq:epscomp}. 
The bound \eqref{eq:epscomp} (a) can be satisfied by controlling the
state observation error $\|\dSD(\dst-\tilde\dst)\|_\dWS$ or the
state error $\|\dst-\tilde\dst \|_\dSS$, respectively,
see \myrefprop{prop:inexoftt}. To ensure \eqref{eq:epscomp} (b), we
have to bound the error $\|\dCO^*(\hat\das-\tilde\das)\|_{\dCS^*}$ or
$\|\hat\das-\tilde\das\|_{\dSS}$, respectively, introduced by the
computed adjoint state, and the errors $\|\dSD(\dst-\tilde\dst)\|_\dWS$
and $\|\dNO'(\dst,\dcn) - \dNO'(\tilde\dst,\dcn)\|_{\lin(\dSS,\dSS^*)}$
due to the computed state, see \myrefthm{thm:mgerr}.
The latter also reduces to estimating $\|\dst-\tilde\dst \|_\dSS$,
see \myreflem{lemma:nlestdet}. 
Hence, it is discussed in the next section how the state and adjoint
equation are discretized and solved adaptively. 
\section{Adaptive solution of the PDEs}
\label{sec:adaptdet}
We now discuss the discretization of the problem, in particular of
the underlying equations, and the a posteriori error estimation.
We use conforming finite element discretizations for the deterministic state and control spaces.
The discretization will be adaptive, \iec we have sequences of nested discrete spaces with their respective bases and linear maps prolongating the coefficients
from coarser to finer spaces. 
We only describe the discretization on a fixed grid, having in mind that the mesh size will be adapted in the final implementation.
In the following, we assume that the domain $\dom\subset\R^2$ is polygonal and that
the restriction $\dCM\vline_{\dCSh}:\dCSh\arr L^2(\dom)$ of the control operator $\dCM$ to any used discrete subspace $\dCSh\subset\dCS$ can be evaluated exactly. 
We exclude the case $\dom\subset\R^3$ here, which leads to a more compact presentation of a posteriori error estimates in \myrefsec{subsec:detapost}. It is possible to generalize many results to the 3D case. 

\subsection{Space discretization} 
\label{subsec:discr}
The domain $\dom$ is partitioned into a finite element mesh yielding a triangulation $\mathcal{T}$. Let $\dSSh\subset\dSS$ denote the discrete subspace of piecewise linear, globally continuous finite element functions with zero boundary data. 
The nodal FE basis of the discrete, deterministic state space is $\{\dbasH_{k_0}\}_{k_0=1}^{d_0}\subset\dSSh\subset\dSS=H^1_0(\dom)$
and the basis of thr discrete control space $\dCSh\subset\dCS = L^2(\domc)$ is denoted by $\{\dbasL_\ell\}_{\ell=1}^{d_\dcn}$. This can also be a nodal FE basis if $\domc$ is a subset of $\dom$ with positive measure or---for finite-dimensional controls---the standard basis of $\R^{d_\dcn} = L^2([d_\dcn])$. In the latter case, no discretization is required. 
The basis functions shall sum to one, \iec $\sum_{k_0=1}^{d_0}{\dbasH_{k_0}(x)} = 1$ and $\sum_{k_\dcn=1}^{d_\dcn}{\dbasL_{k_\dcn}(\tilde x)} = 1$ for all $x\in\dom$, $\tilde x\in\domc$ to perform mass lumping in a meaningful way later. 

In addition to assuming that $\dCM\vline_{\dCSh}: L^2(\domc)\arr L^2(\dom)$ can be evaluated exactly, we match the discretizations of the state and the control space, \iec we use the same grid on $\dom$ and $\domc$ if $\domc$ is a subset of $\dom$ with positive measure. This makes the computation of the gradient of the reduced objective function easier since  $\dRF'(\dcn) = \dCO^* \das + \preg (\dcn,\cdot)_\dCS$.

We define the following matrices: 
\begin{itemize} 
	\item the mass matrix $\dMhH\in \R^{d_0\times d_0}$ for $\dSSh$: $\dMhH_{k_0 l_0} := ( \dbasH_{k_0},  \dbasH_{l_0})_{L^2(\dom)}$,
	\item the lumped mass matrix $\dMlH\in \R^{d_0\times d_0}$ for $\dSSh$: $(\dMlH)_{k_0 k_0} := \sum_{l_0=1}^{d_0}{\dMhH_{k_0 l_0}} = \int_\dom{\dbasH_{k_0} \intd x}$ and $(\dMlH)_{k_0 l_0} = 0$ for $k_0 \neq l_0$, 
	\item the mass matrix $\dMhL\in \R^{d_\dcn\times d_\dcn}$ for $\dCSh$: $\dMhL_{k_\dcn l_\dcn} := ( \dbasL_{k_\dcn}, \dbasL_{l_\dcn})_{L^2(\domc)}$. 
\end{itemize}
Let $\dstc\in\R^{d_0}$ and $\dcnc\in\R^{d_\dcn}$ be the coefficients, representing the discrete state $\dsth$ and control $\dcnh$, respectively. Inserting $\dsth(x) = \sum_{k_0=1}^{d_0} \dstc_{k_0} \dbasH_{k_0}(x)$ and $\dcnh(x) = \sum_{k_\dcn=1}^{d_\dcn} \dcnc_{k_\dcn} \dbasL_{k_\dcn}(x)$ into \eqref{eq:eedse} with the definition \eqref{eq:pdefuna}, and testing with $\dts \equiv \dbasH_{k_0}$ for $k_0\in[d_0]$, the discrete version of the deterministic state equation reads 
\begin{equation} \label{eq:discrpdeweak} 
\begin{array}{ll} 
\dLOc
 \dstc + \dNOc(\dstc) = \dCOc\dcnc + \drsc, & \\ 
\dLOc \in\R^{d_0\times d_0}, \dLOc_{k_0l_0}= (\cfn \nabla \dbasH_{l_0}, \nabla \dbasH_{k_0})_{L^2(\dom)^n}, \quad &\dNOc:\R^{d_0} \arr \R^{d_0}, \dNOc(\dstc) = \dMlH \dnl(\dstc), \\ 
\dCOc\in\R^{d_0\times d_\dcn}, 
\dCOc_{k_0 l_\dcn} = (\dCM\dbasL_{l_\dcn}, \dbasH_{k_0})_{L^2(\dom)}, \quad 
&\drsc\in \R^{d_0}, \drsc_{k_0} = (\drf, \dbasH_{k_0})_{L^2(\dom)}.
\end{array}
\end{equation} 
Due to the ease of implementation and interpolation, a quadrature error is allowed to occur in the discretization of the nonlinearity which is connected to mass lumping: The integral $\int_\dom{\dnl(\dsth)\dbasH_{k_0}\intd x}$ is evaluated inexactly by a quadrature formula, the nodes of which are the finite element grid nodes and the weights of which are the respective entries of the lumped mass matrix. 
We obtain 
\begin{equation} \label{eq:masslumpquad}
\int_\dom{\dnl(\dsth)\dbasH_{k_0}\intd x} \approx \dnl(\dstc_{k_0}) (\dMlH)_{k_0 k_0}.
\end{equation}

Since 
\myrefalgo{algo:tr} is formulated in the space $\dCS$, it is desirable to not make additional errors by mass lumping in the objective function, but to evaluate the $\dCS$- and $\dWS$-inner product exactly. 
Let $\dWS$ be discretized such that $\dSD
\vline_{\dSSh}$ can be evaluated exactly and $\dds
$ can be represented exactly. The discrete subspace $\dWSh$ of $\dWS$ is isomorphic to $\R^{d_\dWS}$ ($d_\dWS\in\N$) equipped with the inner product induced by the symmetric, positive definite matrix $\dMhD\in\R^{d_\dWS\times d_\dWS}$. Let $\dSDc
\in\R^{d_\dWS\times d_0}$ and $\ddsc
\in\R^{d_\dWS}$ be the discrete versions of $\dSD
$ and $\dds
$, respectively. 
Then, the discretized objective function reads 
\begin{equation} \label{eq:discrdetof} 
\dOFc
(\dstc,\dcnc) = \tfrac12 \|\dSDc
\dstc - \ddsc
\|_\dMhD^2 + \tfrac{\preg}{2} \dcnc^\top \dMhL \dcnc, 
\end{equation}
cf. \eqref{eq:eedof}. 
We note that under the stated assumptions, the evaluation of the objective function is exact so that the error in the reduced objective function depends only on the error in the discretized state and \myrefprop{prop:inexoftt} can be applied. 
The discrete version of the deterministic adjoint equation \eqref{eq:detadjeq} is 
\begin{equation} \label{eq:discrdetadjeq} 
\dLOc\dasc + \dMlH (\dnl'(\dstc)\odot \dasc) 
 = -\dSDc^\top \dMhD (\dSDc\dstc - \ddsc),
\end{equation} 
where again the quadrature formula using the finite element nodes has been applied. 
In fact, $\dNOc'(\dstc)\dasc = \dMlH (\dnl'(\dstc)\odot \dasc)$ holds also in the discrete setting and we can identify $\dNOc'(\dstc) = \dMlH\,\diag(\dnl'(\dstc))$.
The gradient of the reduced, deterministic, discretized objective function is then given by 
\begin{equation} \label{eq:discrredgrad}
\nabla \dRFc(\dcnc) = - \dMhL^{-1} \dCOc^\top \dasc + \preg \dcnc, 
\end{equation}
cf. \eqref{eq:pointwiseder}. Note that in typical situations it is not necessary to invert the mass matrix $\dMhL$ to compute the reduced gradient: If, \egc $\domc \subset \dom$ is a subset of positive measure,  $\dCO^*: H^1_0(\dom) \arr L^2(\domc), \das \mapsto \das\vline_{\domc}$ is the canonical embedding $\embed:H^1_0(\dom)\hookrightarrow L^2(\dom)$ combined with restriction of the function to $\domc$, and the grids on $\dom$ and $\domc$ match, the application of $\dMhL^{-1}\dCOc$ consists of a simple extraction of components of the vector $\dasc$ and/or adding zero components for the nodes on $\dbd$. Such situations are favorable because the error in the discrete gradient then only depends on the error in the discrete adjoint state and it is sufficient to apply the error estimate from \myrefthm{thm:mgerr}. 

Once the equations \eqref{eq:computhessd} and \eqref{eq:computhessh} are discretized, the application of the Hessian operator to a direction can be computed via \eqref{eq:drfhess}. 
For this purpose, it only remains to discretize the term in \eqref{eq:computhessh} involving the second derivative $\dNO''$, which is again done by using the FE nodes based quadrature. 
Then, if $\dsdc\in\R^{d_\dcn}$ represents a direction $\dsdh\in \dCSh$, and $\dstc$, $\dasc$ represent the current state and adjoint state, respectively, 
the application of the Hessian to this direction reads 
\begin{equation} \label{eq:discdethess} 
\nabla^2 \dRFc(\dcnc) \dsdc = \dMhL^{-1} \dCOc^\top \discdetcoefstyle{h} + \preg \dsdc,
\end{equation}
where $\discdetcoefstyle{h}$ solves 
\[ 
[\dLOc + \dNOc'(\dstc)] \discdetcoefstyle{h} = \dSDc^\top \dMhD \dSDc \discdetcoefstyle{d} + 
\dMlH \bigl(\dasc\odot \dnl''(\dstc) \odot \discdetcoefstyle{d}\bigr) \quad\text{with }  
\discdetcoefstyle{d} = [\dLOc + \dNOc'(\dstc)]^{-1} \dCOc\dsdc. 
\]

\subsubsection*{Choice of the trust-region model} 
\label{subsec:choicetrm}
Let $\dCSh\subset\dCS$ be the current discrete subspace and let $\dcnh^k\in\dCSh$ be the current iterate, represented by the vector $\dcnc^k\in\R^{d_\dcn}$. The vectors $\tilde\dstc^k$ and $\tilde\dasc^k$ shall (approximately) solve the state equation \eqref{eq:discrpdeweak} with $\dcnc = \dcnc^k$ and the adjoint equation \eqref{eq:discrdetadjeq} with  $\dstc = \tilde\dstc^k$, respectively. 
In order to be able to apply the error estimates from \myrefchap{sec:errestdet}, we choose a quadratic trust-region model $\dmd_k$ for any direction $\dsdh\in\dCSh$ represented by the vector $\dsdc$ as follows: 
\begin{equation}
\dmd_k(\dsdh) = \dmdc_k(\dsdc) := \nabla \dmdc_k(0)^\top \dMhL \dsdc + \tfrac12 \dsdc^\top \dMhL \nabla^2\dmdc_k(0)\dsdc
\end{equation}
The space $\R^{d_\dcn}$ is equipped with the inner product induced by the mass matrix $\dMhL$ and derivatives, such as $\nabla \dmdc_k$, are computed \wrt this inner product. 
To approximate the true gradient sufficiently well, we choose 
\begin{equation} \label{eq:discmodgrad}
\nabla \dmdc_k(0) = - (\dMhL^{-1} \dCOc^\top) \tilde\dasc^k + \preg \dcnc^k
\end{equation}
in light of \eqref{eq:discrredgrad} and \myrefthm{thm:mgerr}. 
In the deterministic case, we choose $\nabla^2 \dmd_k(0)$ to be computed as in \eqref{eq:discdethess} using $\tilde\dstc^k$ and $\tilde\dasc^k$, 
although we would have more freedom to approximate the true Hessian. This is used in the stochastic case \cite{garreisulbrich19-2}.

\subsection{A posteriori error estimation} 
Following \cite{besppowsilv14,bespsilvester16,egsz14,egsztr14,eigel15} we consider the elliptic, nonlinear operator equation 
\begin{equation} \label{eq:paramsteq} 
\hat\dLO\dst + \hat\dNO(\dst) = \hat\drs. 
\end{equation} 
on the Hilbert space $\dSS$ with $\hat \drs\in\dSS^*$. Let
$\hat\dNO:\dSS\arr\dSS^*$ be well-defined, continuous and monotone, but possibly nonlinear, and let 
$\hat\dLO\in\lin(\dSS,\dDS)$ be self-adjoint and boundedly invertible: 
\[ 
\|\hat\dLO\|_{\lin(\dSS,\dDS)} \leq c_\mathrm{max}, \quad \|\hat\dLO^{-1}\|_{\lin(\dDS,\dSS)} \leq c_\mathrm{min}^{-1}.
\] 
This gives rise to the inner product 
\( (\dst,\dts)_{\hat\dLO} := \dupa{\hat\dLO\dst}{\dts}{\dSS}
\) 
and the corresponding energy norm $\|\dst\|_{\hat\dLO} = (\dst,\dst)_{\hat\dLO}^{1/2}$. 

For error estimation, we consider a linear, self-adjoint and elliptic
``reference'' operator $\hat\dLO_\mathrm{ref}\in\lin(\dSS,\dSS^*)$ and
its induced energy norm $\|\cdot\|_{\hat\dLO_\mathrm{ref}}$,
see below.
The choice of $\hat\dLO_\mathrm{ref}$ provides flexibility and could be
$\hat\dLO$ itself or $\hat\dLO_\mathrm{ref} = -\Delta$
for the $H^1_0(\dom)$-norm or some convenient
approximation to $\hat\dLO$. This can be very useful for the stochastic
case, considered in \cite{garreisulbrich19-2}, where $\hat\dLO$ involves
random parameters.
By $(\dst,\dts)_{\hat\dLO_\mathrm{ref}} := \langle \hat\dLO_\mathrm{ref} \dst, \dts \rangle_{\dSS^*,\dSS}$, an alternative inner product on the space $\dSS$ is defined and the equivalence estimate  
\begin{equation} \label{eq:normesta} 
\lambda \langle \hat\dLO \dts, \dts \rangle_{\dSS^*,\dSS} \leq \langle \hat\dLO_\mathrm{ref} \dts, \dts \rangle_{\dSS^*,\dSS} \leq \Lambda \langle \hat\dLO \dts, \dts \rangle_{\dSS^*,\dSS}
\end{equation} 
holds for every $\dts\in\dSS$ with some constants $\lambda,\Lambda\in(0,\infty)$, $\lambda\leq\Lambda$.  
The alternative norm $\|\dst\|_{\hat\dLO_\mathrm{ref}} := \langle \hat\dLO_\mathrm{ref} \dst, \dst
\rangle_{\dSS^*,\dSS}^{1/2}$ on $\dSS$ is equivalent to the usual norm $\|\cdot\|_\dSS$. 
Analogously, defining the inner products and norms on $\dSS^*$ induced by the operators $\hat\dLO^{-1}$ and $\hat\dLO_\mathrm{ref}^{-1}$, one can show the inverse estimates 
\begin{equation} \label{eq:normest} 
\tfrac{1}{\Lambda} \|\tilde \drs\|_{\hat\dLO^{-1}}^2 \leq \dupa{\tilde \drs}{\hat\dLO_\mathrm{ref}^{-1}\tilde\drs}{\dSS} = \| \tilde \drs \|_{\hat\dLO_\mathrm{ref}^{-1}}^2 \leq \tfrac{1}{\lambda} \|\tilde \drs \|_{\hat\dLO^{-1}}^2 \text{ for every $\tilde\drs\in\dSS^*$.}
\end{equation}

Now, let $\dst\in\dSS$ be the unique and exact solution of \eqref{eq:paramsteq}, and let $\tilde\dsth\in\dSSh\subset\dSS$ be an inexact solution living in a subspace $\dSSh$ of $\dSS$ (\egc a finite element subspace), fulfilling 
\begin{equation} \label{eq:defres}
\hat\dLO\tilde\dsth + \hat\dNO(\tilde\dsth) - \hat\drs =: \dre, 
\end{equation}
where $\dre\in\dDS$ is the residual. 
We assume that $\dupa{\dre}{\dtsh}{\dSS}$ can be evaluated exactly for every given $\dtsh\in\dSSh$.

\begin{lemma} \label{lemma:errestres} 
	Let $\dst\in\dSS$ be the solution of \eqref{eq:paramsteq} and let $\tilde\dsth\in\dSSh$. Under the standing assumptions, and with $\dre$ defined in \eqref{eq:defres}, we have
	\begin{equation} \label{eq:errestres} 
	\|\tilde \dsth - \dst\|_{\hat\dLO_\mathrm{ref}} \leq \Lambda \|\dre\|_{\hat\dLO_\mathrm{ref}^{-1}}.
	\end{equation} 
\end{lemma}
\begin{pf} 
	We can estimate using the monotonicity of $\hat\dNO$: 
	\begin{align*} 
\|\tilde\dsth-\dst\|_{\hat\dLO}^2 \leq&{} \langle \hat\dLO(\tilde\dsth-\dst),\tilde\dsth-\dst\rangle_{\dSS^*,\dSS} + \langle \hat\dNO(\tilde\dsth)-\hat\dNO(\dst),\tilde\dsth-\dst\rangle_{\dSS^*,\dSS} =  \langle\dre,\tilde\dsth-\dst\rangle_{\dSS^*,\dSS} \\ 
 =&{} \langle\hat\dLO\hat\dLO^{-1}\dre,\tilde\dsth-\dst\rangle_{\dSS^*,\dSS} = (\hat\dLO^{-1}\dre,\tilde\dsth - \dst)_{\hat\dLO} \leq 
	\| \hat\dLO^{-1}\dre \|_{\hat\dLO}  \|\tilde\dsth - \dst\|_{\hat\dLO}.
	\end{align*} 
	This gives $\|\tilde\dsth-\dst\|_{\hat\dLO} \leq \|\dre\|_{\hat\dLO^{-1}}$ and 
	\begin{equation} 
	\tfrac{1}{\sqrt{\Lambda}} \|\tilde\dsth-\dst\|_{\hat\dLO_\mathrm{ref}} \leq \|\tilde\dsth-\dst\|_{\hat\dLO} \leq \|\dre\|_{\hat\dLO^{-1}} \leq \sqrt{\Lambda} \|\dre\|_{\hat\dLO_\mathrm{ref}^{-1}} 
	\end{equation} 
	by the norm estimates \eqref{eq:normesta} and \eqref{eq:normest}, 
	which yields the result. 
\end{pf} 

For the computation of $\|\dre\|_{\hat\dLO_\mathrm{ref}^{-1}}$ we define $\dtt\in\dSS$ to be the unique solution of the equation $\hat\dLO_\mathrm{ref}\dtt = \dre$. Then it holds that
\begin{equation} \label{eq:resnormw} 
\|\dre\|_{\hat\dLO_\mathrm{ref}^{-1}}^2 = \dupa{\dre}{\hat\dLO_\mathrm{ref}^{-1}\dre}{\dSS} = \dupa{\hat\dLO_\mathrm{ref}\dtt}{\dtt}{\dSS} = \|\dtt\|_{\hat\dLO_\mathrm{ref}}^2.
\end{equation}
We compute a discrete solution $\dtth\in\dSSh$ fulfilling 
\begin{equation} \label{eq:resaux} 
\dupa{\hat\dLO_\mathrm{ref}\dtth}{\dtsh}{\dSS} = \dupa{\dre}{\dtsh}{\dSS} \text{ for all } \dtsh\in\dSSh,
\end{equation} 
\iec $\dtth = \hat\dLOh_\mathrm{ref}^{-1} \dre$, where $\hat\dLOh_\mathrm{ref}:\dSSh\arr\dSS^*$ is the restriction of the operator $\hat\dLO_\mathrm{ref}$ onto the space $\dSSh$ and its inverse is defined in the sense of \eqref{eq:resaux}.
We assume that this equation is solved exactly having our application in mind. 
If this it not the case, the algebraic error caused by the inexact solution of the discrete equation has to be incorporated additionally. 

\begin{lemma} \label{lemma:errestw} 
	Let $\dst,\tilde\dsth,\dre$ be as in \myreflem{lemma:errestres}, and let $\dtt = \hat\dLO_\mathrm{ref}^{-1} \dre$ and $\dtth\in\dSSh$ defined by \eqref{eq:resaux}. Then, under the standing assumptions, we have that 
	\begin{equation} \label{eq:errestresaux} 
	\| \tilde\dsth - \dst \|_{\hat\dLO_\mathrm{ref}}^2 \leq \Lambda^2 \bigl( \|\dtth\|_{\hat\dLO_\mathrm{ref}}^2 + \|\dtt - \dtth \|_{\hat\dLO_\mathrm{ref}}^2 \bigr).
	\end{equation}  	
\end{lemma}
\begin{pf} 
	Combining \eqref{eq:errestres} and \eqref{eq:resnormw} results in 
	\begin{equation}  
	\| \tilde\dsth - \dst \|_{\hat\dLO_\mathrm{ref}}^2 \leq \Lambda^2 \bigl( \|\dtth + \dtt - \dtth \|_{\hat\dLO_\mathrm{ref}}^2 \bigr) = \Lambda^2 \bigl( \|\dtth\|_{\hat\dLO_\mathrm{ref}}^2 + \|\dtt - \dtth \|_{\hat\dLO_\mathrm{ref}}^2 \bigr), 
	\end{equation} 
	where the last equality is due to \eqref{eq:resaux} and $\dtth\in\dSSh$, cf. the proof of \cite[\citethm 5.1]{egsz14}. 
\end{pf} 

The first summand in \eqref{eq:errestresaux} turns out to be the purely algebraic error contribution caused by solving a discretized version of \eqref{eq:paramsteq} inexactly: 
\begin{equation}  
\|\dtth\|_{\hat\dLO_\mathrm{ref}}^2 = \dupa{\dre}{\hat\dLOh_\mathrm{ref}^{-1}\dre}{\dSS} = \dupa{\hat\dLO \tilde\dsth + \hat\dNO(\tilde\dsth) - \hat\drs}{\hat\dLOh_\mathrm{ref}^{-1}(\tilde\dsth + \hat\dNO(\tilde\dsth) - \hat\drs)}{\dSS}.
\end{equation} 
The second summand will be estimated by a posteriori error estimates for \eqref{eq:resaux}. 

\subsubsection*{Realization of the a posteriori error estimator} \label{subsec:detapost} 
We discuss the realization of a deterministic a posteriori error estimator for the estimation of the term $\| \dtt - \dtth\|_{\hat\dLO_\mathrm{ref}}$ for the example from \myrefsec{subsec:pdeex} with  the deterministic state equation \eqref{eq:eedse} and the adjoint equation \eqref{eq:detadjeq}. This is an adaption of the ideas presented in \cite[\citechap 1]{verf} and \cite[\citechap 2]{ainsworth} to our setting. 

We define in analogy to \eqref{eq:pdefuna}, but with slight differences: 
\begin{equation} \label{eq:opdefapost}
\begin{array}{ll}
\dupa{\hat\dLO\dst}{\dts}{\dSS} := \displaystyle\int_\dom{ \hat\cfn\, \nabla \dst \cdot \nabla \dts + \hat\cft \dst\dts \intd x},  
&\dupa{\hat\dNO(\dst)}{\dts}{\dSS} := \displaystyle\int_\dom{\hat\dnl(\dst)\dts\intd x}, \\[2ex] 
\dupa{\hat\drs}{\dts}{\dSS} := \displaystyle\int_\Omega{\hat\drf \dts \intd x}, 
&\dupa{\hat\dLO_\mathrm{ref}\dst}{\dts}{\dSS} := \displaystyle\int_\dom{ \hat\cfn_\mathrm{ref} \nabla \dst \cdot \nabla \dts + \hat\cft_\mathrm{ref} \dst\dts \intd x} 
\end{array}
\end{equation} 
with $\hat\cft\in L^\infty(\dom)$, $\hat\cft(x) \geq 0$ for \alme $x \in \dom$ and the reference coefficients $\hat\cfn_\mathrm{ref}$ (uniformly positive) and $\hat\cft_\mathrm{ref}$ (nonnegative).
The function $\hat\dnl\in\cont^2(\R,\R)$ shall also be increasing and fulfill \eqref{eq:phiddgrowth}.

\begin{rem} \label{rem:apstadeq} The setting covers all important equations and operators: 
	\begin{itemize} 
		\item For  $\hat\cft \equiv 0$, $\hat\dnl \equiv \dnl$, and $\hat\drf = \dCM \dcn + \drf$ we get the state equation \eqref{eq:eedse} with the operators defined in \eqref{eq:pdefuna}. 
		\item If, \egc $\dSD \equiv\embed:H^1_0(\dom)\hookrightarrow L^2(\dom)$, we get the adjoint equation \eqref{eq:detadjeq} for $\hat\cft \equiv \dnl'(\tilde\dsth)$,  $\hat \dnl\equiv 0$ and $\hat\drf = -(\dSD\tilde\dsth - \ddsh)$. 
		\item For $\hat\cfn_\mathrm{ref} \equiv \cfn$, $\hat\cft_\mathrm{ref} \equiv 0$, we obtain $\hat\dLO_\mathrm{ref} = \dLO$. For $\hat\cfn_\mathrm{ref} \equiv 1$ and $\hat\cft_\mathrm{ref} \equiv 0$ we get the $H^1_0(\dom)$-norm inducing operator. Changing to $\hat\cft_\mathrm{ref} \equiv 1$, the $H^1(\dom)$-norm is induced. 
	\end{itemize}
\end{rem}

We use the FE discretization described in \myrefsec{subsec:discr} with the triangulation $\mathcal{T}$ and assume that the coefficient functions $\hat\cfn)$ and $\hat\cfn_\mathrm{ref}$ are piecewise constant on the triangles. 
	This is done to simplify the explanations and results in this section. Quadrilateral elements, cf. \cite{ainsworth}, higher order FE functions, or not piecewise constant coefficient functions could be included quite simply, but would result in more complicated formulas or distinctions of cases.

With $\dts\in\dSS$ we get
\begin{align*} 
&(\dtt - \dtth,\dts)_{\hat\dLO_\mathrm{ref}} = \dupa{\dre - \hat\dLO_\mathrm{ref} \dtth}{\dts}{\dSS} = \\ 
&\sum_{T\in\mathcal{T}} \Bigl( \int_T\hat\cfn \nabla \tilde\dsth\cdot\nabla\dts + \hat\cft\tilde\dsth\dts + \hat\dnl(\tilde\dsth)\dts - \hat{\drf}\dts - \hat\cfn_\mathrm{ref} \nabla \dtth \cdot\nabla \dts - \hat\cft_\mathrm{ref}\dtth\dts \intd x \Bigr) = \\ 
&\sum_{T\in\mathcal{T}} \Bigl(\int_T -\mathrm{div}(\hat\cfn \nabla \tilde\dsth)\dts + \mathrm{div}(\hat\cfn_\mathrm{ref} \nabla \dtth) \dts + \bigl(\hat\cft\tilde\dsth + \hat\dnl(\tilde\dsth) - \hat\drf - \hat\cft_\mathrm{ref}\dtth\bigr)\dts  \intd x \\ 
&\qquad + \int_{\del T}{\bigl(\hat\cfn \nabla \tilde\dsth - \hat\cfn_\mathrm{ref} \nabla \dtth\bigr)\cdot\mathfrak{n}_T\ \dts \intd S} \Bigr),
\end{align*}
where $\mathfrak{n}_T$ is the outer unit normal of the triangle $T$. Since $\hat\cfn$ and $\hat\cfn_\mathrm{ref}$ are piecewise constant on the triangles and we use piecewise linear ansatz functions, 
$\mathrm{div}(\hat\cfn_\mathrm{ref}\nabla\dtth) \equiv 0 \equiv \mathrm{div}(\hat\cfn\nabla\tilde\dsth)$ holds on each element $T$. Therefore, using $(\dtt - \dtth,\dtsh)_{\hat\dLO_\mathrm{ref}} = 0$, we get 
\begin{equation*} 
\begin{split}
&(\dtt - \dtth,\dts)_{\hat\dLO_\mathrm{ref}} = (\dtt - \dtth,\dts - \dtsh)_{\hat\dLO_\mathrm{ref}} = \\ 
&\sum_{T\in\mathcal{T}} \Bigl( \int_T{ \bigl(\hat\cft\tilde\dsth + \hat\dnl(\tilde\dsth) - \hat\drf - \hat\cft_\mathrm{ref}\dtth\bigr)(\dts - \dtsh)  \intd x} +  \int_{\del T}{\bigl(\hat\cfn \tfrac{\del}{\del\mathfrak{n}_T} \tilde\dsth - \hat\cfn_\mathrm{ref} \tfrac{\del}{\del\mathfrak{n}_T} \dtth\bigr)(\dts-\dtsh) \intd S} \Bigr)
\end{split}
\end{equation*}
for arbitrary $\dtsh\in\dSSh$. Since $\tilde\dsth$ is bounded and continuous on $\overline{\dom}$ and $\hat\dnl:\R\arr\R$ is continuous, $\hat\dnl(\tilde\dsth)$ belongs to $L^2(\dom)$. Due to $\hat\cft,\hat\cft_\mathrm{ref}\in L^\infty(\dom)$, we also have $\hat\cft\tilde\dsth,\hat\cft_\mathrm{ref}\dtth\in L^2(\dom)$. The integrals over the triangle boundaries $\del T$ are considered edge-wise: If an edge $E$ belongs to $\dbd$, this part of the integral vanishes. Interior edges also appear in the integral over the boundary of a neighboring triangle. Thus, the sum over all triangle boundary integrals can be collected to integrals over all interior edges $E\in\mathcal{E}^0$, denoting by $\mathcal{E}$ the set of all edges and by $\mathcal{E}^0$ the set of all interior edges. There, the normal jumps involving the discrete solutions $\tilde\dsth$ and $\dtth$ appear: 
\[
\llbracket \dbasH \rrbracket_{E}(x) :=  \lim_{t\arr 0+}{\dbasH(x + t\mathfrak{n}_E)} - \lim_{t\arr 0+}{\dbasH(x - t\mathfrak{n}_E)}, 
\]
where $\mathfrak{n}_E$ is a unit normal vector corresponding to $E$, cf. \cite[\citesec 1.1]{verf}. 

We estimate 
\begin{equation} \label{eq:apostfeconb}
\begin{split} 
(\dtt - \dtth,\dts)_{\hat\dLO_\mathrm{ref}} \leq
&{}  
\sum_{T\in\mathcal{T}}{ \| \hat\cft\tilde\dsth + \hat\dnl(\tilde\dsth) - \hat\drf - \hat\cft_\mathrm{ref}\dtth \|_{L^2(T)} \| \dts - \dtsh \|_{L^2(T)} } \\ 
&{} + \sum_{E\in\mathcal{E}^0}{\| \llbracket (\hat\cfn\nabla \tilde\dsth - \hat\cfn_\mathrm{ref} \nabla\dtth)\cdot\mathfrak{n}_E \rrbracket_E \|_{L^2(E)} \| \dts - \dtsh \|_{L^2(E)}}
\end{split}
\end{equation}
If we insert the Clément interpolant $\dtsh\in\dSSh$ of $\dts$ and use that $(\dtt - \dtth, \dts)_{\hat\dLO_\mathrm{ref}} \leq c\cdot \eta(\dtth) \cdot \|\dts\|_{\hat\dLO_\mathrm{ref}}$ for all $\dts\in\dSS$ yields $\|\dtt-\dtth\|_{\hat\dLO_\mathrm{ref}} \leq c\cdot \eta(\dtth)$, a similar estimation as in \cite[\citesec 1.2]{verf} or \cite[\citesec 2.2]{ainsworth} can be performed, giving 
\begin{align} 
\| \dtt - \dtth \|_{\hat\dLO_\mathrm{ref}} &\leq c_\mathcal{T} c_{\hat\dLO_\mathrm{ref}} \Bigl( \sum_{T\in\mathcal{T}}{\eta_T(\tilde\dsth)^2} + \sum_{E\in\mathcal{E}^0}{\eta_E(\tilde\dsth)^2} \Bigr)^{1/2}, \quad \text{where} \label{eq:apostestdet} \\
\eta_T(\tilde\dsth) &:= h_T \| \hat\cft\tilde\dsth + \hat\dnl(\tilde\dsth) - \hat\drf - \hat\cft_\mathrm{ref}\dtth \|_{L^2(T)}, \label{eq:defetat} \\ 
\eta_E(\tilde\dsth) &:=  h_E^{1/2} \| \llbracket (\hat\cfn\nabla \tilde\dsth - \hat\cfn_\mathrm{ref} \nabla\dtth)\cdot\mathfrak{n}_E \rrbracket_E \|_{L^2(E)}. \label{eq:defetae}
\end{align} 
The constant $c_\mathcal{T}>0$ depends only on the smallest angle in the triangulation $\mathcal{T}$ and the coercivity constant $c_{\hat\dLO_\mathrm{ref}}>0$ is chosen such that $\|\dst\|_{H^1(\dom)} \leq c_{\hat\dLO_\mathrm{ref}} \|\dst\|_{\hat\dLO_\mathrm{ref}}$ holds for all $\dst\in\dSS$. The diameters of the triangles and edges are denoted by $h_T$ and $h_E$, respectively. 


The overall error estimator looks as follows: 
\begin{theorem} 
	\label{thm:detapostfeerr}
	Let $\tilde \dsth \in \dSSh$ (linear finite element space on the polygonal domain $\dom\subset\R^2$) be given and let $\dst\in\dSS$ be the exact solution of \eqref{eq:paramsteq}, where the respective operators are defined as in \eqref{eq:opdefapost}. Furthermore, let $\hat\cfn$ and $\hat\cfn_\mathrm{ref}$ be piecewise constant and define $\dtth$ by \eqref{eq:resaux} and \eqref{eq:defres}. 
	Then, 
	\begin{equation} \label{eq:detapostfeerrthm}
	\| \tilde\dsth - \dst \|_{\hat\dLO_\mathrm{ref}}^2 \leq \Lambda^2 \|\dtth\|_{\hat\dLO_\mathrm{ref}}^2 + \Lambda^2 c_\mathcal{T}^2 c_{\hat\dLO_\mathrm{ref}}^2 \Bigl( \sum_{T\in\mathcal{T}}{\eta_T(\tilde\dsth)^2} + \sum_{E\in\mathcal{E}^0}{\eta_E(\tilde\dsth)^2} \Bigr)
	\end{equation} 
	holds with $\Lambda$ from \eqref{eq:normesta}, $c_\mathcal{T}, c_{A_\mathrm{ref}}$ from \eqref{eq:apostestdet}, and $\eta_T(\tilde\dsth), \eta_E(\tilde\dsth)$ as in \eqref{eq:defetat}, \eqref{eq:defetae}. 
\end{theorem} 
\begin{pf} 
	Combining \eqref{eq:errestresaux} and \eqref{eq:apostestdet} yields the desired result. 
\end{pf}
In practice, we obtain always a negligible algebraic error $\|\dtth\|_{\hat\dLO_\mathrm{ref}}$ by applying Newton's method to the discrete equation. 
To adaptively solve \eqref{eq:paramsteq} with the operators \eqref{eq:opdefapost}, we assign half of the edge error $\eta_E(\tilde\dsth)$ to each of the two neighboring triangles. Based on that, we mark all triangles with the largest error contributions which constitute a certain amount $\vartheta_\eta\in(0,1)$ of the total error, \egc $\vartheta_\eta = 30\%$ in our implementation, see \cite[\citesec 7.1]{egsz14}, a so-called Dörfler strategy \cite{doerfler}. These triangles are refined regularly, \iec divided into four triangles of the same shape. To avoid hanging nodes, additional triangles have to be divided into two new ones possibly.

\section{Implementation and numerical results}
\label{sec:numdet}
The inexact trust-region method (\myrefalgo{algo:tr}) is implemented in \textsc{Matlab} R2017b to solve different instances of the model problem presented in \myrefchap{sec:probdet}. In order to solve the arising PDEs, the adaptive solution technique described in \myrefchap{sec:adaptdet} is used. The objective function evaluation and gradient error are estimated as derived in \myrefchap{sec:errestdet}. 
For this purpose, we consider the following concrete setups of the model problem \eqref{eq:optconprobdet}: 
\begin{itemize} 
	\item The domain $\dom := (-1,1)^2\setminus (-1,0]^2 \subset\R^2$ is the polygonal L-shaped domain. 
	The initial FE mesh  contains 113 nodes. 
	\item The coefficient function is $\cfn \equiv 1$ and the reference coefficients are  $\hat\cfn_\mathrm{ref} \equiv 1$ and $\hat\cft_\mathrm{ref} \equiv 0$ 
	so that $\|\cdot\|_{\dLO_\mathrm{ref}} \equiv \|\cdot\|_{H^1_0(\dom)}$ and the constant $c_{\dLO_\mathrm{ref}}$ introduced in \eqref{eq:apostestdet} comes from the Poincaré inequality $\|\cdot\|_{H^1(\dom)} \leq c_{\dLO_\mathrm{ref}} \|\cdot\|_{H^1_0(\dom)}$. In \eqref{eq:normesta} we have $\Lambda = 1$. 
	\item $\dCS = L^2(\dom)$, \iec $\domc=\dom$, $\dCM \equiv I:L^2(\dom)\arr L^2(\dom)$, 
	$\drf \equiv 0$, and $\dnl(t) := t^3$. 
	\item The observation space is $\dWS = L^2(\dom)$ and $\dSD \equiv \embed: H^1_0(\dom) \hookrightarrow\hookrightarrow L^2(\dom)$. 
	\item The desired state $\dds(\cdot) \equiv \dds\in L^2(\dom)$ is 
	$\dds(x) = 1$ (first setup) and $\dds(x) = 9(x_1^3 - x_1)(x_2^3 - x_2)$ (second setup), a polynomial which fulfills the zero  boundary conditions on $\dom$ and is very smooth around the corner point $x=0$.
	\item We take $\preg = 10^{-3}$ and 
	$\dCSad := \{\dcn\in L^2(\dom): \dcn(x) \leq 14 \text{ for \alme } x\in\dom\}$, where the upper bound is chosen such that it becomes active, but the optimal state is in the order of magnitude of the desired state.  
	\item We initialize the algorithm with $\dcn^0 = 0$. 
\end{itemize}

The constants required for error estimation are set as follows: 
In \myrefthm{thm:mgerr} and in \myreflem{lemma:nlestdet}, we choose the Sobolev constant $c_{\tilde\er} = c_\ep = c_4 = 0.5$ because $c_2 \approx 0.3$ can be estimated numerically. 
In \eqref{eq:apostestdet}  we choose $c_\mathcal{T} c_{A_\mathrm{ref}} = 1$. 
Even if the real constants are underestimated by these choices, the algorithm still works because we need to know the error only up to a fixed, possibly unknown multiplicative constant. In fact, an unrealistic choice of constants can be compensated by the choice of the error functions in the trust-region algorithm. 


\subsection{Implementation details} 
\myrefalgo{algo:tr} is implemented such that it 
is suitable for optimal control applications. Therefore, the objective function and gradient evaluations accept initializations for the state and the adjoint state, a refined version of which is returned and used for further computations. 
All relevant functions, such as the control, the state, and the adjoint state are kept on matched grids to facilitate the computation. We keep all grid refinements stemming from the gradient computation and the projected linesearch for further iterations, but discard the ones caused by objective function evaluations, which sometimes requires high accuracy. 
Keeping a fine FE 
space for further iterations would make the algorithm slow. 
To find a possibly better step than the generalized Cauchy step found by the projected Armijo linesearch with suitably refined projection, we apply a semismooth Newton method \cite{qisun,Ulbrich02,HIK02,Ulbrich11} 
with the generalized Cauchy point as initial iterate. 
As it might be difficult to handle the control constraints and the
trust-region constraint simultanously, we replace the latter in
\eqref{eq:aptrsubprob} by a quadratic regularization. The resulting search direction is projected onto  $\dCSad - \dcn^k$ and possibly scaled such that it satisfies the constraints of \eqref{eq:aptrsubprob}. 
For the application of semismooth Newton in function space we refer to \cite[\citechap 2]{hinzeoptpde} and \cite{Ulbrich11}
and for details of an implementation for a discretized problem to \cite{garreisulbrich17}.

To make sure that all required error bounds in \myrefalgo{algo:tr} are satisfied, we use the strategy proposed in \myrefsec{subsec:gencauchy}. The parameter settings for the trust-region algorithm as well as the inexact projection and the projected linesearch are listed in \myreftable{table:trparam}. 
\begin{table}[h] 
	\normalsize
	\myrefalgo{algo:tr}, see \cref{sec:formalgo,subsec:gencauchy}: \\[1ex] 
	\begin{tabular}{p{4em}|l} 
		$\pssn$ & $\pssn = \tfrac{1}{\preg} = 10^3$ \\ 
		$\ptrconsttilde{}$, $\mathfrak{e}$ & $\ptrconsttilde{\critmeas} = 200$, $\ptrconsttilde{\modgrad} = 200$,  $\ptrconsttilde{\proj} = 0$ (exact projection), $\ptrconsttilde{\objfun} = 10^8$, $\mathfrak{e}_\mathrm{\objfun} = 1.1$ \\ 
		$(\ptrfs_k)_{k\in\N_0}$ & $\ptrfs_k = \tfrac{1000}{k+1}$ \\ 
		$\ptrrad$ & $\ptrradmax = 10^4$, $\ptrrad_0 = 1$ \\
		$\prq_i$, $\prf_i$ & $\prqo = 0.3$, $\prqt = 0.7$, $\pcdc = 0.2$, \quad $\prfo = 0.5$, $\prft = 1.0$, $\prfe = 2.0$ 
	\end{tabular} \\[2ex] 
	Inexact projection and projected linesearch, see \myrefsec{subsec:gencauchy}: \\[1ex] 
	\begin{tabular}{p{4em}|l} 
		$\ptrconst{}$ & $\ptrconst{\lsproj} = 0.5$, $\ptrconst{\armfac} = 0.5$, $\ptrconst{\armred} = 10^{-2}$, $\ptrconst{\armfirst} = 10^{-3}$, $\ptrconst{\cauchydecr} = 10^{-2}$ \\
		$\ptrconsttilde{\linesearcho}$, $\ptrconsttilde{\linesearcht}$ & $\ptrconsttilde{\linesearcho} = \tfrac37$ ($c_\mathrm{\proj} = 1$, $\ptrconsttilde{\linesearcho} = 0.7$), \quad $\ptrconsttilde{\linesearcht} = \frac{1}{1 - c_\mathrm{\proj}\ptrconsttilde{\linesearcho}} = \tfrac74 $, see \myrefrem{rem:linesearch} \\ 
	\end{tabular} 
	\caption{Parameters used in \myrefalgo{algo:tr}}
	\label{table:trparam}	
\end{table}
Experimentation for the parameter choices was necessary in case of the error bound parameters $\ptrconsttilde{\critmeas} > 0$,  $\ptrconsttilde{\modgrad} > 0$, and $\ptrconsttilde{\objfun} > 0$ because they reflect how good the applied error estimators are or compensate unknown constants. They have been chosen such that no unsuccessful iterations occur and the grid refinement happens not too fast. In particular, the high value chosen for $\ptrconsttilde{\objfun}$ comes also from the fact that we overestimate the error given in \myrefprop{prop:inexoftt}, because we measure the state error in the $H^1_0(\dom)$-norm although the $L^2(\dom)$-error would be sufficient. 

In the adaptive solution of the PDEs  and the adaptive computation of the projection, we 
stop the refinement if $2\cdot 10^5$ FE nodes would be exceeded so that the algorithm solves the discretized problem on the finest mesh at the end. 
We stop the algorithm if $\chi_k(0) < 10^{-4}$. 
Note that in the unconstrained case this would correspond to having $\|\nabla\dmd_k(0)\| < 10^{-7}$ because $\pssn = 10^3$ is chosen, cf. \eqref{eq:apapprcritmeas}. 

\subsection{Results}  
\begin{figure} 
	\begin{center} 
		\includegraphics[width = 0.49\textwidth, clip=true, trim = 14cm 1.5cm 14cm 2cm]{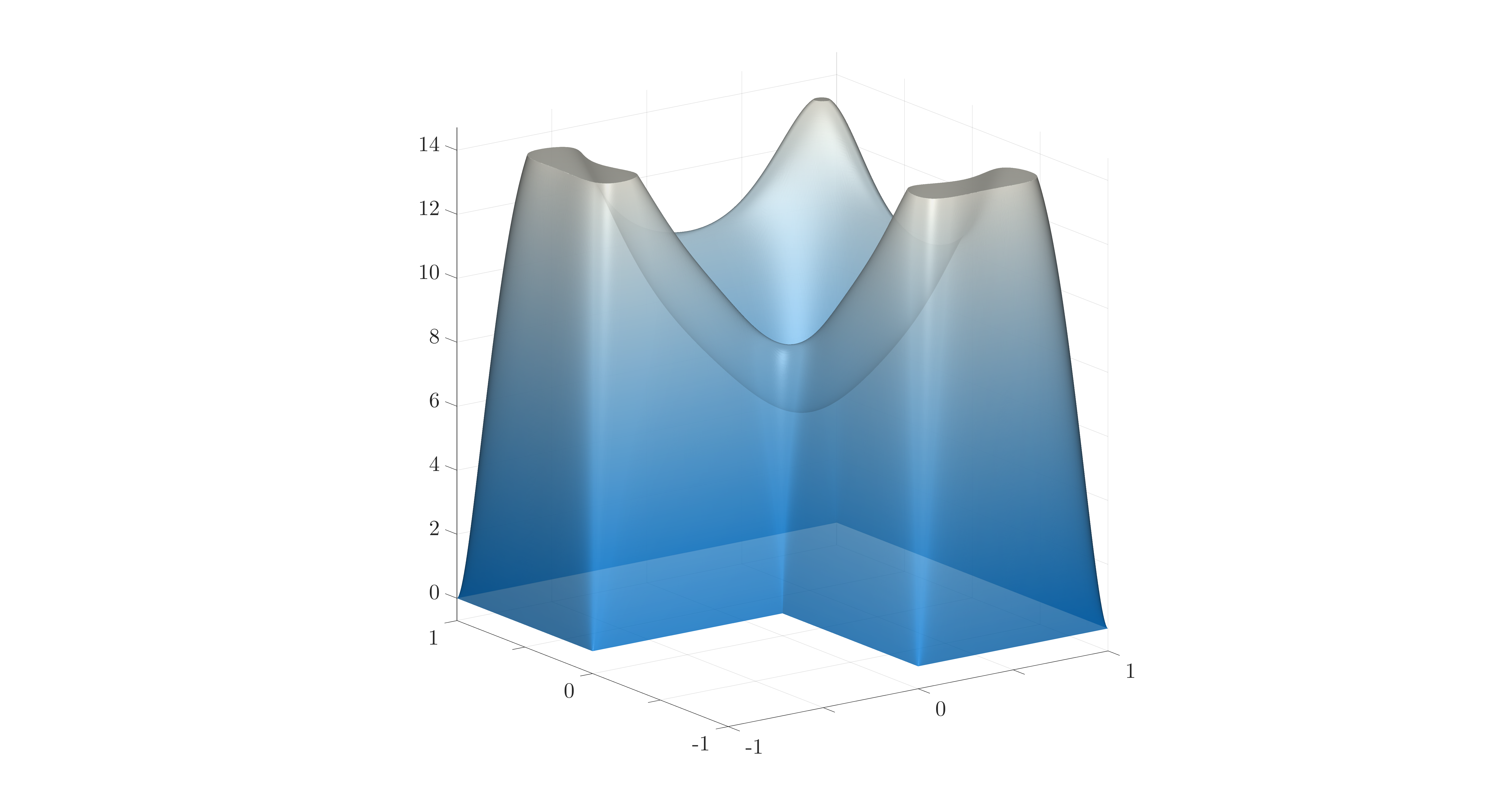} \hspace*{0em} 
		\includegraphics[width = 0.49\textwidth, clip=true, trim = 14cm 1.5cm 14cm 2cm]{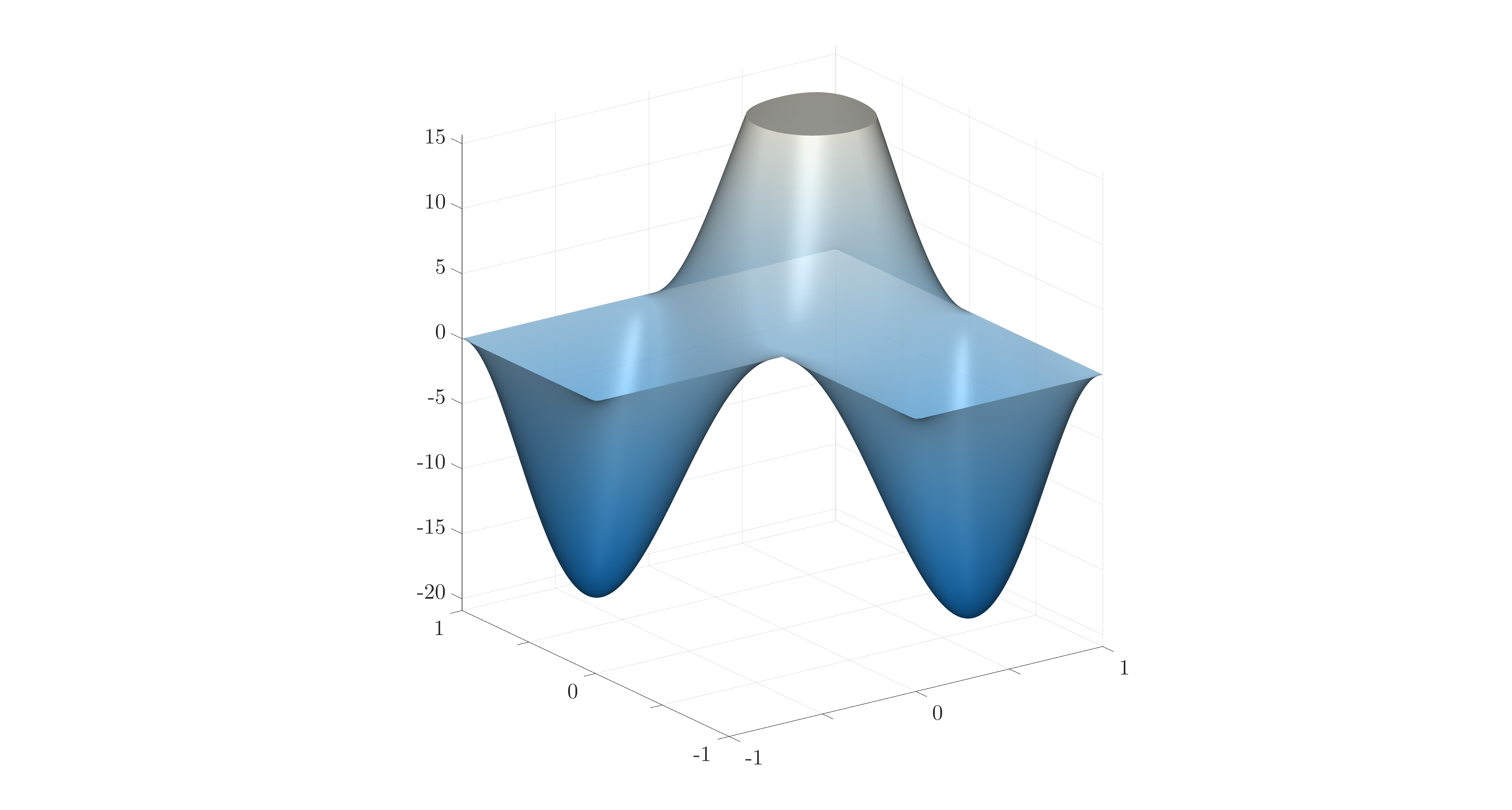}
	\end{center}
	\vspace*{-1ex}
	\caption{Optimal controls for the $\dds\equiv 1$ (left) and $\dds(x) = 9(x_1^3 - x_1)(x_2^3 - x_2)$ (right).}
	\label{fig:detcons} 
\end{figure}

\begin{figure} 
	\begin{center}
		\includegraphics[width = 0.39\textwidth, clip=true, trim = 15cm 1.5cm 15cm 1.5cm]{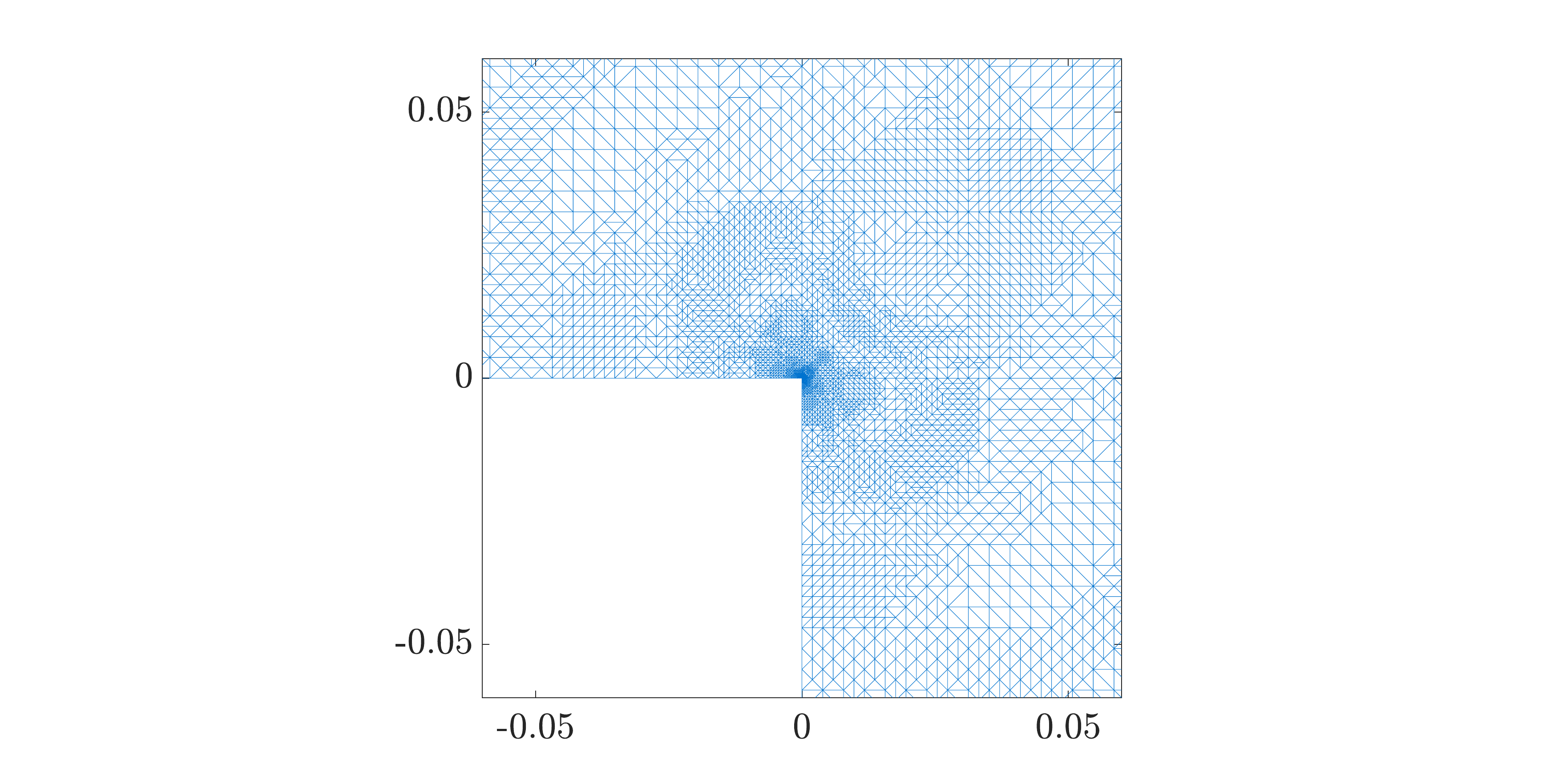}
		\includegraphics[width = 0.39\textwidth, clip=true, trim = 15cm 1.5cm 15cm 1.5cm]{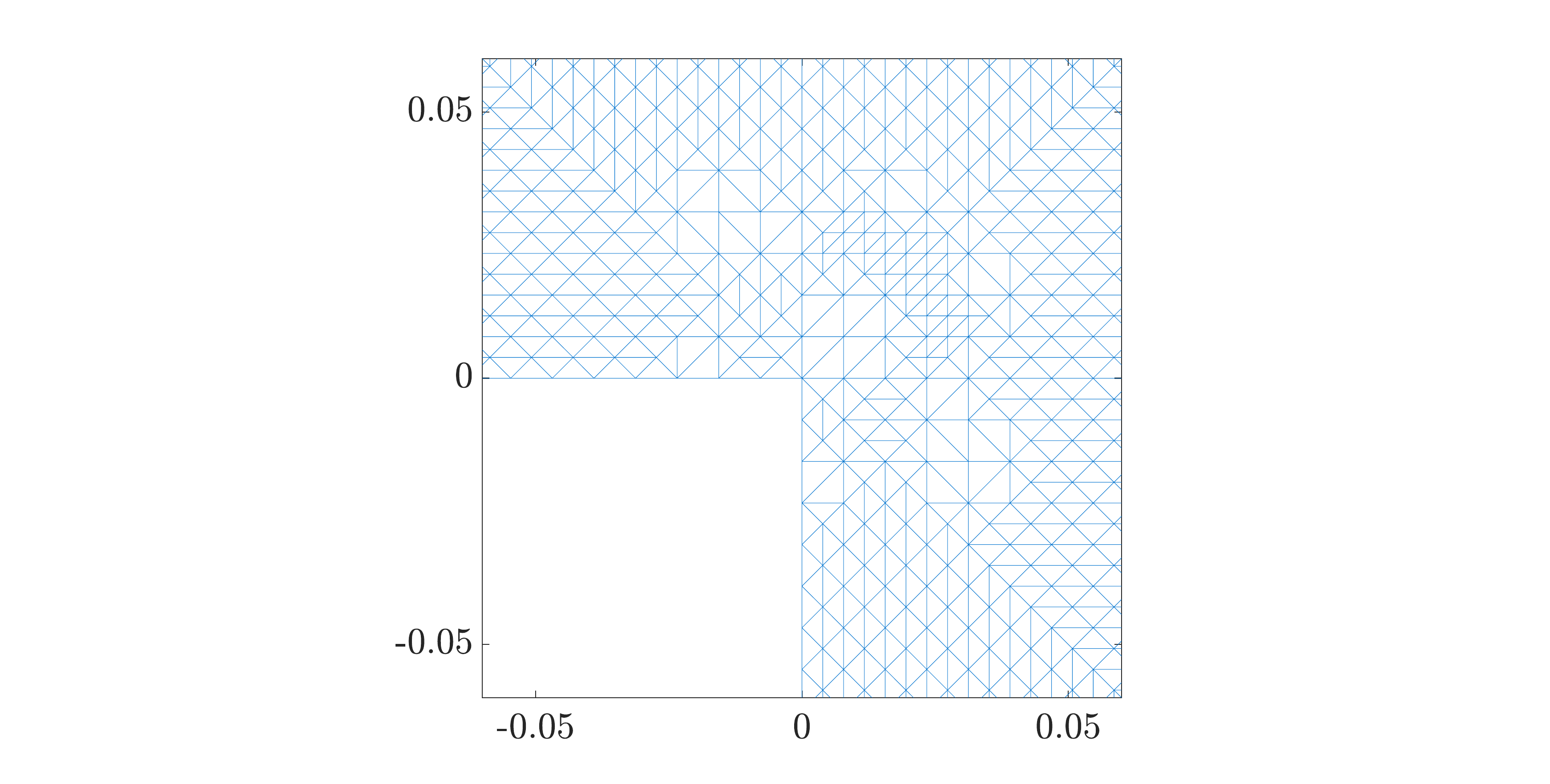} \\ 
		\includegraphics[width = 0.39\textwidth, clip=true, trim = 15cm 1.5cm 15cm 1.5cm]{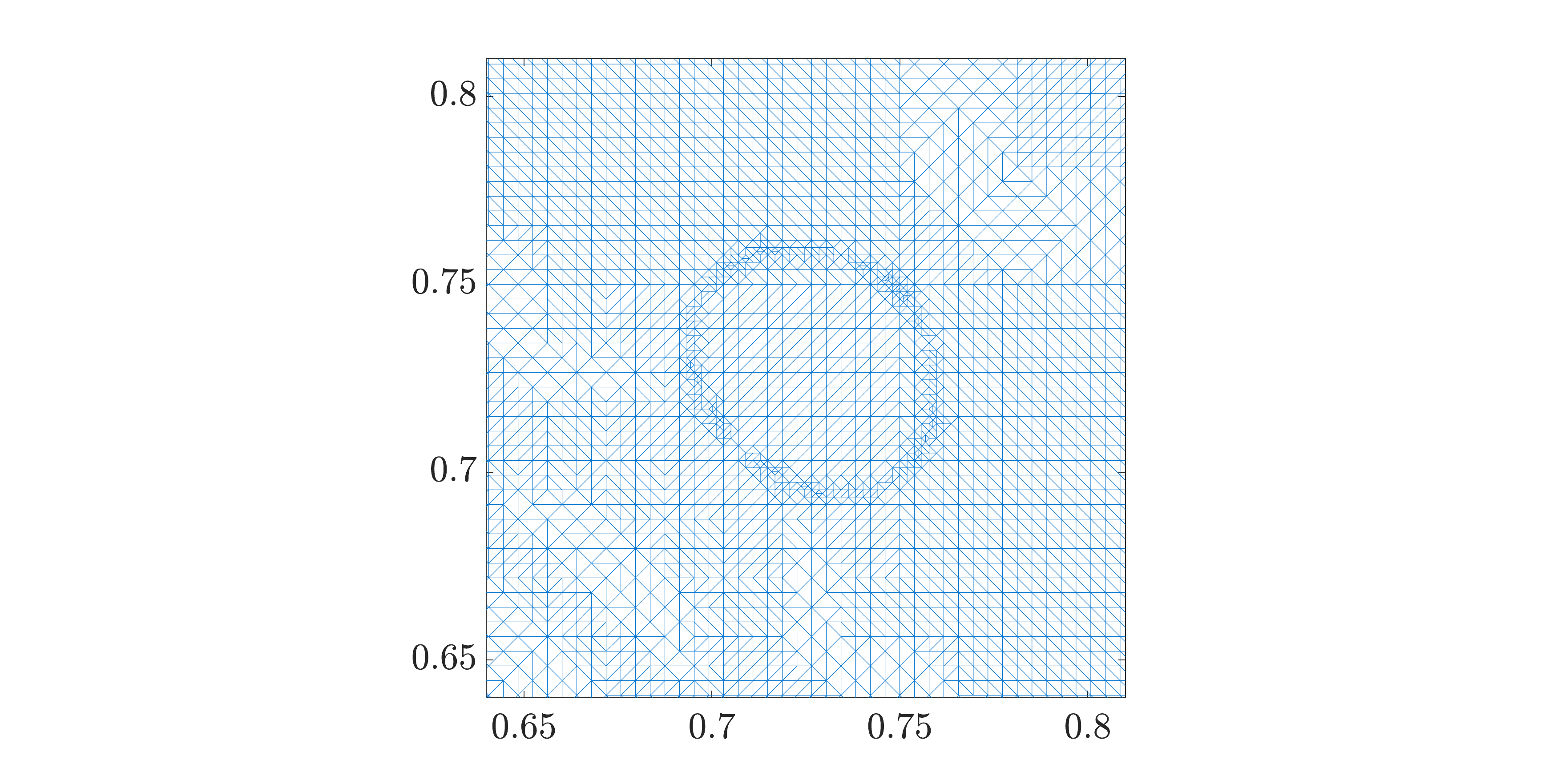}
		\includegraphics[width = 0.39\textwidth, clip=true, trim = 15cm 1.5cm 15cm 1.5cm]{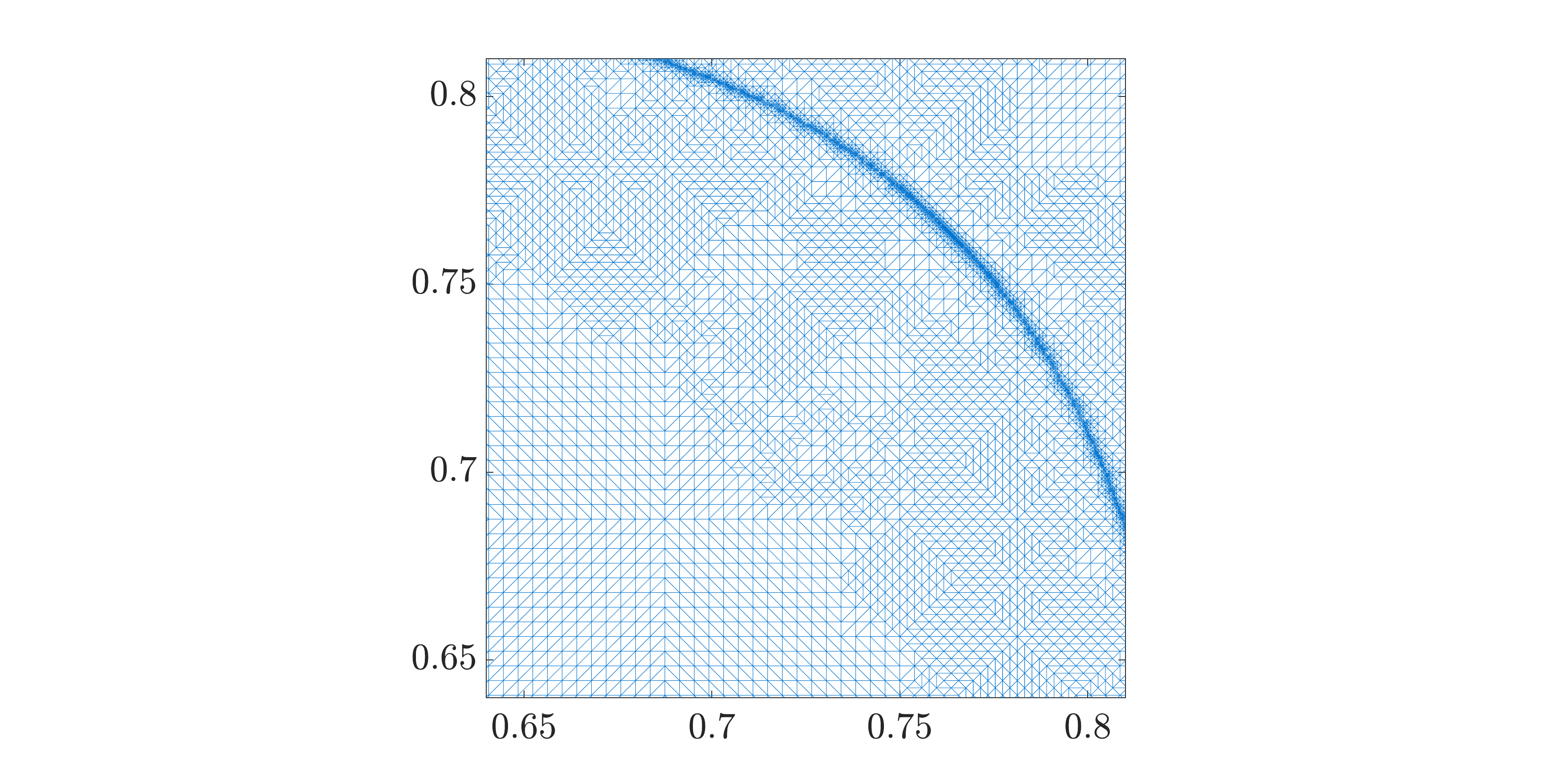}
	\end{center}
	\vspace*{-1ex}
	\caption{Details of the final meshes for $\dds\equiv 1$ (left) and $\dds(x) = 9(x_1^3 - x_1)(x_2^3 - x_2)$ (right).}
	\label{fig:detmeshes} 
\end{figure}

The computed optimal controls are depicted in \myreffig{fig:detcons}. The different active sets and (lacking) smoothness around $x=0$ can be recognized. 
Details of the FE meshes obtained in the final iteration of the algorithm 
are shown in \myreffig{fig:detmeshes}. Around the corner $x = 0$, the mesh is refined locally in the first setup due to the adaptive solution of the PDE. This does not happen in the second setup, where the solution is smooth around this point.  Furthermore, the boundaries of the respective active sets of the controls are resolved by the meshes due to the refined projection. 

\begin{figure} 
	\begin{center}
		\includegraphics[width = 0.80\textwidth, clip=true, trim = 4cm 2.5cm 4cm 1.5cm]{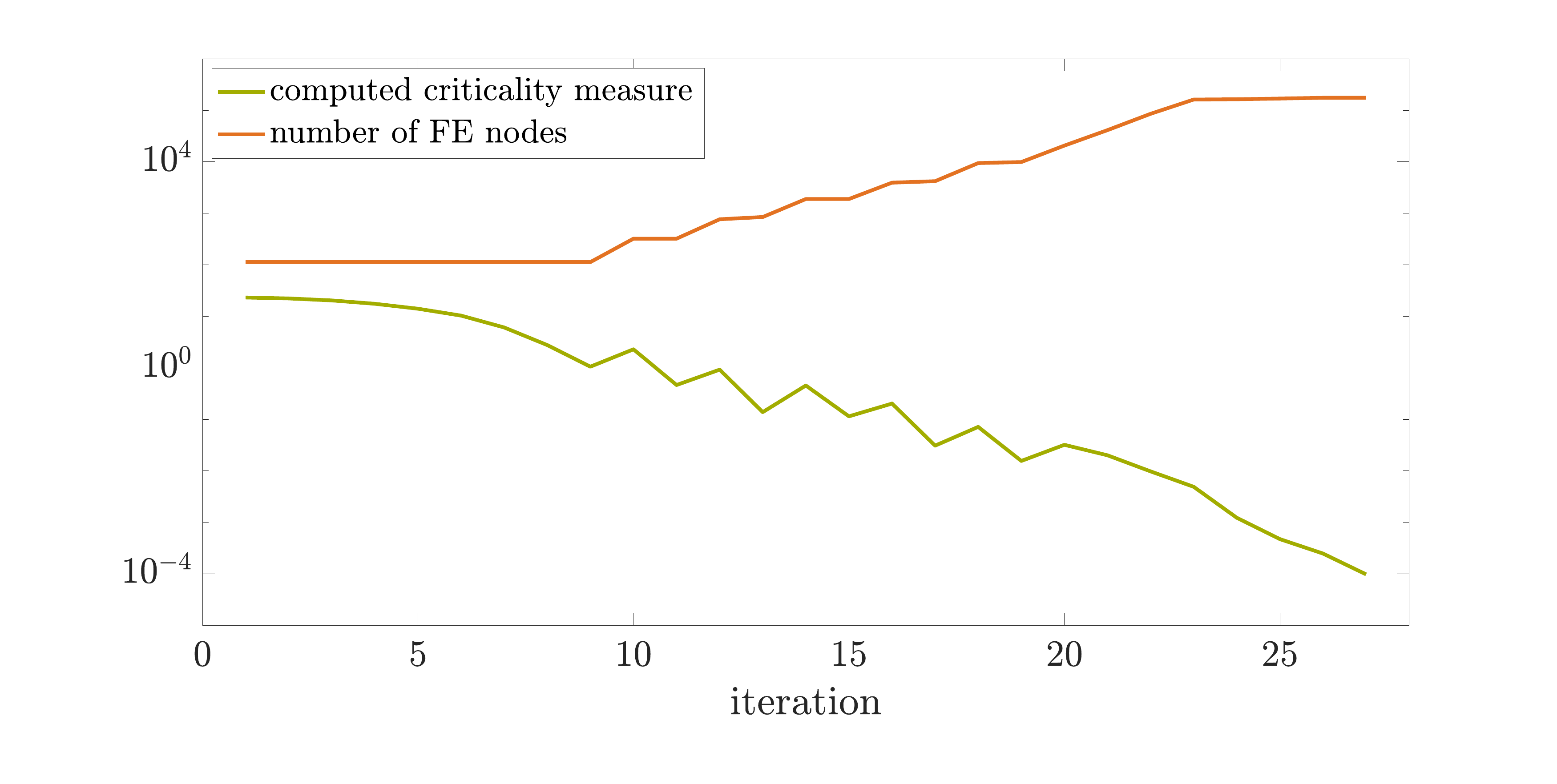}  
	\end{center}
	\vspace*{-1ex}
	\caption{Convergence and refinement plot for  $\dds\equiv 1$.}
	\label{fig:detoneconv} 
\end{figure}

The convergence for the first setup is shown in \myreffig{fig:detoneconv}. The number of FE nodes increases until it reaches the allowed upper bound.  The criticality measure decreases in general until the desired tolerance is reached. But by refining the mesh the inexactness of the computed criticality measure is recognized sometimes. Then the computed criticality measure on the refined mesh is larger than the one on the coarser grid. We have to mention that it is not worth counting iterations in this setting. Typically, the first iterations run very fast within some seconds.
For instance, the first 16 iterations needed to decrease the computed optimality measure from $23.2$ to $3.09\cdot 10^{-2}$ take about 19 seconds in total on our machine. 
Only the last iterations required to obtain the desired high accuracy last increasingly longer so that the total computing time is around 22 minutes. The last three iterations, during which the computed criticality measure is decreased from $1.23\cdot 10^{-3}$ to $0.98\cdot 10^{-4}$, take approximately 13 minutes.
Thus, for reducing the criticality measure to approximately $10^{-3}$, which
due to $\tau=10^3$ corresponds to a gradient norm of $10^{-6}$ in the
unconstrained case, takes approximately 9 minutes. Concerning these
runtimes, it should be mentioned that our \textsc{Matlab} implementation was
not explicitly optimized for speed.

\section{Conclusions and Outlook} 
\label{sec:concl}
We have presented an inexact trust-region algorithm suitable for rather general optimization problems in Hilbert space with smooth objective function and a closed, convex constraint set. As an essential ingredient, it allows for inexact evaluations of the objective function and its gradient as well as the projection onto the feasible set. 
The required bounds are computable and offer the possibility to include unknown, multiplicative constants. All of this is essential when solving problems in infinite-dimensional spaces, which have to be discretized, and where error estimates involve unknown constants. As an example, we have shown the application of the algorithm to a class of optimal control problems with a semilinear, elliptic PDE.
The proposed procedure is chosen such that it can be generalized to problems with PDEs with uncertain coefficients and a stochastic Galerkin discretization using low-rank tensors. This is the topic of our subsequent paper
\cite{garreisulbrich19-2}, which builds on the results of this work,
presents a suitable function space setting for the stochastic case, and develops
a posteriori error estimators for all sources of inexactness,
including the stochastic discretization and the inexactness in the solution of discretized PDEs.
The latter occurs due to computations using low-rank tensors, which make the approach more efficient,
but require rounding by rank truncation to maintain this efficiency.


\begin{acknowledgements}
The work of the first author was partially supported by ``TopMath'', which is a graduate program of the Elite Network of Bavaria, Germany, and a graduate center of TUM Graduate
School. The authors also acknowledge support by the Deutsche Forschungsgemeinschaft (DFG, German Research Foundation)
-- Projektnummer 188264188/GRK1754 -- through the International Research Training Group ``Optimization and Analysis for Partial Differential Equations with Nonsmooth
Structures''.
\end{acknowledgements}

\bibliographystyle{spmpsci}
\bibliography{litsg}
\end{document}